\documentclass[11pt,reqno]{amsart}
\usepackage[a4paper,margin=1.1in]{geometry}
\usepackage{amssymb,mathtools,xcolor}
\usepackage[T1]{fontenc}
\usepackage{lmodern,booktabs,enumitem,tikz}
\usepackage[expansion=false]{microtype}
\usetikzlibrary{arrows.meta}
\definecolor{pine}{HTML}{04635D}
\definecolor{navy}{HTML}{203C59}
\definecolor{clay}{HTML}{A24424}
\definecolor{fog}{HTML}{80909C}
\usepackage{hyperref}
\hypersetup{colorlinks,linkcolor={red!50!black},citecolor={blue!50!black},urlcolor={blue!75!black},
  pdftitle={Bhargava Cubes and Laurent Phenomenon Algebras},
  pdfauthor={Jiarui Fei and Chenxin Xue},
  bookmarksnumbered=true,bookmarksdepth=3}
\setlist[enumerate]{label=\textup{(\roman*)},leftmargin=*,itemsep=2pt}
\setlist[itemize]{leftmargin=*,itemsep=2pt}
\allowdisplaybreaks
\numberwithin{equation}{section}

\newtheorem{mainthm}{Theorem}

\newtheorem{theorem}{Theorem}[section]
\newtheorem{prop}[theorem]{Proposition}
\newtheorem{lem}[theorem]{Lemma}
\newtheorem{cor}[theorem]{Corollary}
\theoremstyle{definition}
\newtheorem{example}[theorem]{Example}
\theoremstyle{remark}
\newtheorem{remark}[theorem]{Remark}

\newcommand{\Z}{\mathbb Z}
\newcommand{\Q}{\mathbb Q}
\newcommand{\NN}{\mathbb N}
\newcommand{\V}{\mathcal V}
\newcommand{\T}{\mathcal T}
\newcommand{\F}{\mathcal F}
\newcommand{\bO}{\mathcal O}
\newcommand{\RZ}{R_{\Z}}
\newcommand{\SZ}{S_{\Z}}
\newcommand{\RQ}{R_{\Q}}

\newcommand{\Alab}{\mathsf A}
\newcommand{\Zlab}{\mathsf Z}
\newcommand{\Blab}{\mathsf B}
\newcommand{\mn}{\varnothing}
\newcommand{\sfA}{a_{\mn}}
\newcommand{\sfZ}{z_N}
\newcommand{\fh}{\widehat F}
\newcommand{\ex}{\mathbin{\longleftrightarrow}}
\newcommand{\wt}{\operatorname{wt}}
\newcommand{\Frac}{\operatorname{Frac}}
\newcommand{\Tr}{\operatorname{Tr}}
\newcommand{\Nm}{\operatorname{N}}
\newcommand{\pol}{\operatorname{pol}}
\newcommand{\SL}{\operatorname{SL}}
\newcommand{\doi}[1]{\href{https://doi.org/#1}{doi:\nolinkurl{#1}}}
\newcommand{\arxiv}[1]{\href{https://arxiv.org/abs/#1}{arXiv:#1}}
\newcommand{\para}[1]{\par\medskip\noindent\textbf{#1.}\enspace\ignorespaces}

\newcommand{\cubevertices}{%
  \coordinate (o) at (0,0);
  \coordinate (u) at (2.52,0);
  \coordinate (v) at (2.52,2.15);
  \coordinate (w) at (0,2.15);
  \coordinate (h) at (1.12,.98);
  \coordinate (s) at (3.64,.98);
  \coordinate (f) at (3.64,3.13);
  \coordinate (t) at (1.12,3.13);
}
\newcommand{\Pic}{\operatorname{Pic}}
\newcommand{\Cd}{\mathcal C_d}
\begin{document}
\title[Bhargava cubes and LP algebras]{Bhargava Cubes and Laurent Phenomenon Algebras}
\author{Jiarui Fei}
\address{School of Mathematical Sciences, Shanghai Jiao Tong University, Shanghai, China}
\email{jiarui@sjtu.edu.cn}
\author{Chenxin Xue}
\address{School of Mathematical Sciences, Shanghai Jiao Tong University, Shanghai, China}
\email{xcx0711@sjtu.edu.cn}
\thanks{The authors were supported in part by the National Natural Science Foundation of China (Nos.~12571038).}
\date{}

\begin{abstract}
We construct a rank-five Laurent phenomenon algebra on Bhargava cubes and describe its 192 clusters by marked paths.
For each discriminant $-4d<0$ and each prescribed bound on the number of factors, we choose positive integral representatives of all projective classes with positive definite forms in a single fibre of the frozen variables.
Coordinatewise multiplication relative to an identity cube then computes Bhargava composition in every cluster.

Fixing a second frozen boundary at any of three adjacent corners gives Gauss composition.
We characterize the identity cubes for which the three laws admit simultaneous integral representatives whose diagonal product is the identity cube itself.
A homogeneity criterion for positive Laurent expansions detects the two-dimensional torus on which multiplication is independent of the cluster.
It reduces the diagonal equality to a test on six cluster variables.
\end{abstract}
\maketitle
\setcounter{tocdepth}{1}
\vspace{-\baselineskip}
{\linespread{0.89}\selectfont\tableofcontents}
\vspace{-1.75\baselineskip}

\section{Introduction}
Bhargava associates three binary quadratic forms to a $2\times2\times2$ integral cube by slicing it in the three coordinate directions.
If their common discriminant is nonzero and each form is primitive, the three proper classes have product one under Gauss composition \cite[Theorem~1]{Bhargava}.
Bhargava composition of cube classes amounts to composing the three form classes separately \cite[Theorem~2]{Bhargava}.
Can we choose integral representatives and coordinates in which multiplication computes this law on cubes?
Which changes of coordinates preserve the resulting cube?

At discriminant $-20$, Example~\ref{ex:hexagon} gives a symmetric cube $E_*$ representing the identity and a cube $X$ whose class has order two.
We multiply corresponding entries and divide each product by the entry of $E_*$ at the same vertex.
The square of $X$ represents the identity but differs from $E_*$, since at one vertex $54^2/18=162\ne18$.
Multiplying $X$ by its two cyclic permutations recovers $E_*$ exactly.

We construct a Laurent phenomenon algebra on cubes using norm identities in quadratic rings.
For positive cubes, comparing products before and after mutation singles out a two-dimensional torus.
On each of its orbits all 192 clusters give the same product.

\subsection{The functions on a cube}
Let $N=\{1,2,3\}$ index the coordinate directions.
We identify a vertex with the subset $B\subseteq N$ of coordinates equal to $2$, the other coordinates being $1$.
Write $a_B$ for the entry of a generic cube at $B$.
We also use the three coordinates as a subscript, so $\sfA=a_{111}$, $a_{\{2\}}=a_{121}$ and $a_N=a_{222}$.
Write $B^c=N\setminus B$ and use juxtaposition for union in subset indices.
Thus $Bi=B\cup\{i\}$ and $ij=\{i,j\}$ for distinct directions $i,j$.
For example, $a_{12}$ and $a_{221}$ denote the same entry.
We work in the polynomial ring $\Q[\mathbf a]$ on these eight entries, where $\mathbf a=(a_B)_{B\subseteq N}$.

For $i\in N$, take the slices $M_i$ and $M_i'$ at coordinates $1$ and $2$ in direction $i$.
Their rows and columns correspond to the two remaining directions in increasing order.
Define
\begin{equation}\label{eq:forms}
  Q_i(x,y)=-\det(xM_i-yM_i')=p_i x^2-2b_i xy+r_i y^2 .
\end{equation}
The common discriminant $D=4(b_i^2-p_i r_i)$ is \emph{Cayley's hyperdeterminant} \cite{Cayley}. Set
\begin{equation}\label{eq:scale}
 d=-D/4,\qquad z_B=\frac{(-1)^{|B|}}{4}\frac{\partial D}{\partial a_{B^c}},
 \qquad h_{ij}=b_i b_j-d \quad(i\ne j).
\end{equation}
We call the negative determinant of a face its \emph{face norm}, so the two slices have face norms $p_i$ and $r_i$.
We call $z_B$ the \emph{half-trace} at $B$.
Section~\ref{sec:cubes} identifies it with half the trace of a product in a quadratic algebra.
Let $v_i$ be the norm of the face through $B$ in direction $i$, so $v_i=p_i$ for $i\notin B$ and $v_i=r_i$ for $i\in B$.
Then
\[ p_i r_i=b_i^2+d,\qquad v_jv_k=\frac{z_B^2+d a_B^2}{v_i}\qquad(\{i,j,k\}=N). \]
The second identity gives the exchange at a vertex.

\subsection{Results}
A \emph{Laurent phenomenon algebra}, or \emph{LP algebra}, in the sense of Lam and Pylyavskyy \cite{LP} is generated over a coefficient ring by variables grouped into clusters.
The common size of the clusters is the \emph{rank} of the algebra.
A \emph{mutation} replaces one variable $x$ by a new variable $x^\star$ and prescribes the exchanges in the new cluster.
The product $xx^\star$ is the \emph{exchange Laurent polynomial} for $x$.
The \emph{cluster complex} consists of the sets contained in some cluster.
A \emph{minimal nonface} is a set of cluster variables contained in no cluster although each proper subset lies in a cluster.
The intersection of the Laurent rings of all clusters, with the same coefficient ring, is the \emph{upper algebra}.
A cluster together with its exchange polynomials is a \emph{seed}.
We call a collection of seeds \emph{normalized} when seeds that agree up to units already coincide.
Section~\ref{sec:lp} gives the precise rules.

Consider the set of functions
\begin{equation}\label{eq:vars}
 \V=\{a_B,z_B:B\subseteq N\}\ \cup\
 \{p_i,r_i,b_i:i\in N\}\ \cup\ \{h_{ij}:1\le i<j\le 3\}\ \cup\ \{d\}.
\end{equation}
We take $\F=\{\sfA,\sfZ,d\}$ as the \emph{frozen variables}, which generate the coefficient ring and are never mutated.
The other functions in \eqref{eq:vars} will be \emph{mutable}.
A \emph{cluster chart} uses a cluster and the frozen variables as coordinates wherever the cluster variables are nonzero.
For $K=\Z$ or $\Q$, let $S_K=K[\F]$ and $R_K=K[\V]$, with both rings viewed inside $\Q[\mathbf a]$.
A \emph{cluster monomial} is a product of nonnegative powers of the variables of a single cluster, including the empty product.
A \emph{standard monomial} is a cluster monomial times a monomial in the frozen variables.

\begin{mainthm}\label{thm:main}
For $K=\Z$ or $\Q$, there is a normalized LP algebra of rank five over the polynomial ring $S_K$ with the following properties.
\begin{enumerate}
\item Its mutable variables are the 26 functions in $\V\setminus\F$.
Its 192 clusters correspond to the marked paths with an auxiliary edge described in Section~\ref{sec:paths}.
\item Its cluster complex is a subdivision of the boundary of a $5$-simplex.
Each cluster contains two face norms in distinct directions.
\item The algebra and its upper algebra both equal $R_K$. More explicitly,
\[ \RQ=\Q[\mathbf a],\qquad \RZ=\Z[\mathbf a,b_1]. \]
Both equalities hold without inverting any frozen variable.
\item The cluster monomials form an $S_K$-basis of $R_K$.
The relations among the 29 functions admit a monic Gr\"obner basis over $\Z$ whose leading monomials are the 157 squarefree quadratics and 20 squarefree cubics corresponding to the minimal nonfaces of the cluster complex.
\end{enumerate}
\end{mainthm}

A shortest path takes three steps from $111$ to $222$, one in each direction.
We \emph{mark} a vertex, a step, or the square spanned by two consecutive steps.
We choose an auxiliary edge meeting the mark in exactly one vertex.
Its two faces give two norms and the steps give the remaining three variables (Figure~\ref{fig:paths}).
For each of the six orders of the directions there are four vertex marks, three step marks and two square marks.
They allow three, four and four choices of the auxiliary edge, respectively.
This gives $6(4\cdot3+3\cdot4+2\cdot4)=192$.

\para{Composition in one fibre}
A \emph{frozen fibre} consists of the cubes with prescribed values of $\sfA,\sfZ,d$.
A real cube is \emph{positive} if every function in $\V$ takes a positive value on it, and \emph{positive integral} if all these values are positive integers.
An integral cube of nonzero discriminant is \emph{projective} if each $Q_i$ is primitive, that is, its three coefficients have greatest common divisor one.
For a positive integer $d$ let $\Cd$ be the group of $\SL_2(\Z)^3$-orbits of projective cubes of discriminant $-4d$ with all three forms positive definite, under Bhargava's composition.
Write $[X]$ for the orbit of such a cube $X$.

\begin{mainthm}\label{thm:composition}
For every positive integer $d$ there are positive integers $m,c$ and a positive integral representative $X_g$ of each $g\in\Cd$, all with
\[ (\sfA,\sfZ,d)=(1,c,d),\qquad z_{\mn}=m. \]
Let $E=X_1$ represent the identity. For any $g,h\in\Cd$ there is a positive integral cube $Y$ in the same fibre with $[Y]=gh$ and
\begin{equation}\label{eq:law}
 f(Y)=\frac{f(X_g)f(X_h)}{f(E)}\qquad(f\in\V).
\end{equation}
Any one cluster and the frozen values determine $Y$.
More generally, for any fixed $k\ge2$ we can choose the representatives so that the formula with numerator $\prod_{i=1}^r f(X_{g_i})$ and denominator $f(E)^{r-1}$ gives a positive integral representative of $g_1\cdots g_r$ for every $1\le r\le k$.
\end{mainthm}

The product $Y$ may differ from the chosen $X_{gh}$.
In Section~\ref{sec:composition} we determine when the formula gives an integral cube on a two-dimensional torus orbit.
Proposition~\ref{prop:rigidity} shows that independence of the cluster, even for squares, forces this torus orbit.
Example~\ref{ex:compose} illustrates the formula and the divisibility condition for discriminant $-20$.

\para{Three Gauss laws}
An integral change of basis of determinant one in each direction preserves the cube class and can change the frozen functions.
We call the ordered triple of frozen functions a \emph{frozen boundary}.
For $B\subseteq N$ consider the \emph{corner boundary}
\[ \F_B=(a_B,(-1)^{|B|}z_{B^c},d). \]
Thus $\F_{\mn}$ lists the original frozen functions.
Proposition~\ref{prop:cornerboundaries} characterizes these eight choices up to signs by a unipotent invariance condition.
For the representatives constructed in the proof of Theorem~\ref{thm:composition}, fixing $\F_{\mn}$ and $\F_{\{1\}}$ recovers Gauss composition (Theorem~\ref{thm:gauss}).
The three adjacent corners give three choices for this second boundary.

Let $G$ be the Gauss group of proper classes of primitive positive definite binary quadratic forms of discriminant $-4d$.
We write its operation multiplicatively and identify a cube class with its ordered triple of form classes, whose product is one \cite[Theorems~1 and~2]{Bhargava}.
Fix a positive integral representative $E_*$ of the identity and write $b_i=b_i(E_*)$.
The relevant integer is the gcd of the six entries away from the two opposite corners,
\[ g(E_*)=\gcd\{a_B(E_*):\mn\ne B\subsetneq N\}. \]
For a positive divisor $s$ of $g(E_*)$ let $\chi_*(s)$ be the proper class of the form
\[ s x^2-2b_i xy+\frac{b_i^2+d}{s}y^2 . \]
The form is integral and primitive, and its class is independent of $i$, as we show in Section~\ref{sec:reconstruction}.
For each integer $k\ge1$ let $D_k(E_*)$ be the largest positive integer whose $k$th power divides $g(E_*)$.
In particular, $s\mid D_k(E_*)$ if and only if $s^k\mid g(E_*)$.
We define the \emph{normalized product} $X\star Y$ based at $E_*$ to be the cube $Z$ satisfying $f(Z)=f(X)f(Y)/f(E_*)$ for all $f\in\V$, whenever such a cube exists.
It is unique since $\V$ includes the entries.
For a list of $r$ cubes we use the analogous product with denominator $f(E_*)^{r-1}$ and take the empty product to be $E_*$.

By Bhargava's correspondence \cite[Theorem~12]{Bhargava}, the map
\begin{equation}\label{eq:cyclic}
 \Phi:G^3\longrightarrow\Cd,\qquad (A,B,C)\longmapsto (CB^{-1},AC^{-1},BA^{-1})
\end{equation}
induces an isomorphism $G^3/\operatorname{diag}(G)\simeq\Cd$, where $\operatorname{diag}(G)=\{(A,A,A):A\in G\}$.
Any two coordinate factors suffice to recover Bhargava's composition.

\begin{mainthm}[Simultaneous realization of the three Gauss laws]\label{thm:reconstruction}
Fix a positive integral representative $E_*$ of the identity and an integer $k\ge1$.
Consider three families of positive integral projective cubes $Y_i(A)$, indexed by $i\in N$ and $A\in G$, subject to the following requirements.
\begin{enumerate}
\item $Y_i(1)=E_*$. On the $i$th family both $\F_{\mn}$ and $\F_{\{i\}}$ are constant.
The classes $[Y_i(A)]$ give the restriction of $\Phi$ to the $i$th factor.
\item For each $i$ choose at most $k$ members of the $i$th family, allowing repetitions.
Let $A,B,C$ be the Gauss products of the chosen parameters in the respective families, with empty product one.
Multiplying all the chosen cubes under $\star$ in any order gives a representative of $\Phi(A,B,C)$.
Every partial product is positive integral and projective, lies in the original frozen fibre and can be computed in any of its cluster charts.
\item For every $A\in G$ we have $Y_1(A)\star Y_2(A)\star Y_3(A)=E_*$ as cubes.
\end{enumerate}
Such families exist at $E_*$ if and only if
\begin{equation}\label{eq:fixedcriterion}
 \bigl\{\chi_*(s):s>0,\ s\mid D_k(E_*)\bigr\}=G .
\end{equation}
For all positive integers $a,d,k$ there exists such an $E_*$ with $\sfA(E_*)=a$.
\end{mainthm}

The bound $k=1$ allows mixed products with at most one member from each family.
The case $k=2$ also realizes every pairwise product within a family.
By Corollary~\ref{cor:many} we may even prescribe how many representatives of each class to choose in one fibre for products of bounded length.
The product of the three cyclic permutations in Example~\ref{ex:hexagon} illustrates \textup{(iii)} for the nontrivial form class of discriminant $-20$.

\para{The local test}
For a positive real cube $E$, let $T(E)$ be its orbit under
\[ a_B\longmapsto a_B/\lambda_B,\qquad \lambda_B=\prod_{i\in B}\lambda_i,\qquad \lambda_i>0,\quad \lambda_1\lambda_2\lambda_3=1. \]
We call $T(E)$ the \emph{composition torus} based at $E$.
We use only the positive real orbit, with identity $E$.
Given a positive real cube $X$ with the same frozen values as $E$, define its \emph{normalized square} $S_C^E(X)$ in a cluster $C$ by
\[ x(S_C^E(X))=x(X)^2/x(E)\quad(x\in C), \]
keeping the frozen values unchanged.
These coordinates determine a unique positive cube by \eqref{eq:local} and Corollary~\ref{cor:positive}.

\begin{mainthm}[Local characterization of the composition torus]\label{thm:localtorus}
Fix a positive real cube $E$ and any cluster $C$.
A positive real cube $X$ in the same frozen fibre belongs to $T(E)$ if and only if
\[ S_C^E(X)=S_{C'}^E(X) \quad\text{for each cluster $C'$ obtained from $C$ by one mutation}. \]
In that case the normalized square agrees in all 192 charts.

The same neighbors test whether a product returns to $E$.
For an integer $r\ge2$ let $X_1,\ldots,X_r$ be positive points of this fibre and suppose
\begin{equation}\label{eq:localproduct}
 \prod_{\nu=1}^r y(X_\nu)=y(E)^r\qquad(y\in C).
\end{equation}
If this equality holds in each neighboring cluster, then every $X_\nu$ belongs to $T(E)$ and the equality holds for every $y\in\V$.

For either test the minimum number of neighbors sufficient for all positive inputs at fixed $E$ is three for the 24 clusters with a vertex mark and face norms $p_i,r_j$, and two for the other 168 clusters.
\end{mainthm}

The proof uses a general criterion for positive LP patterns (Proposition~\ref{prop:homogeneity}).
Equality in the weighted arithmetic--geometric mean inequality forces the monomials of each exchange to have the same weight.
These weights propagate under mutation.
For the diagonal relation of Theorem~\ref{thm:reconstruction}, we can replace the two neighboring clusters at a suitable initial cluster by a single variable reached after two mutations.
Corollary~\ref{cor:six} separates this test on six variables from the divisibility and form-class conditions.
\subsection{Functions on vertices, faces and diagonals}
At a vertex $B$ we have the entry $a_B$ and the half-trace $z_B$.
By \eqref{eq:scale} the derivative of $D$ with respect to $a_B$ is a scalar multiple of the half-trace at $B^c$.
We associate the product $a_B z_{B^c}$ to the directed body diagonal from $B$ to $B^c$.
The two slices in \eqref{eq:forms} carry $p_i,r_i$, and we attach $b_i$ to the four parallel edges that join corresponding entries of the slices.

\begin{figure}[htbp]
\centering
\begin{tikzpicture}[x=1cm,y=1cm,
 wire/.style={line width=.5pt,draw=black!68},
 ghost/.style={draw=fog,densely dashed,line width=.5pt},
 arrow/.style={draw=navy,line width=1pt,-{Stealth[length=2mm,width=1.6mm]}},
 lab/.style={font=\small,inner sep=1.5pt}]
\foreach \m/\xx in {1/0,2/5.13,3/10.26}{
\begin{scope}[shift={(\xx,0)}]
 \cubevertices
 \ifnum\m=2
   \fill[pine!12] (o)--(u)--(s)--(h)--cycle;
   \fill[pine!12] (w)--(v)--(f)--(t)--cycle;
 \fi
 \ifnum\m=3
   \fill[pine!12] (o)--(u)--(f)--(t)--cycle;
 \fi
 \draw[ghost] (o)--(h)--(s) (h)--(t);
 \draw[wire] (o)--(w)--(t)--(f)--(s)--(u)--cycle (w)--(v)--(u) (v)--(f);
 \ifcase\m\or
   \draw[arrow] (h)--(v);
   \fill[navy] (h) circle (1.2pt) (v) circle (1.2pt);
   \node[lab,navy,below] at (1.48,.84) {$a_{211},z_{211}$};
   \node[lab,navy,above] at (2.12,2.30) {$a_{122},z_{122}$};
 \or
   \draw[clay,line width=1.35pt] (o)--(w) (u)--(v) (s)--(f);
   \draw[clay,densely dashed,line width=1.2pt] (h)--(t);
   \node[lab,clay,left] at (0,1.08) {$b_3$};
   \node[lab,pine] at (1.73,.45) {$p_3$};
   \node[lab,pine] at (1.88,2.67) {$r_3$};
 \or
   \draw[arrow,densely dashed] (o)--(f);
   \draw[arrow,densely dashed] (u)--(t);
   \draw[pine,line width=1.4pt] (o)--(t) (u)--(f);
   \node[lab,below] at (o) {$111$};
   \node[lab,below] at (u) {$121$};
   \node[lab,above] at (t) {$212$};
   \node[lab,above] at (f) {$222$};
   \node[lab,pine] at (1.58,.43) {$h_{13}$};
 \fi
\end{scope}}
\end{tikzpicture}
\caption{The arrow on the left carries $a_{211}z_{122}$. The middle cube shows the coefficients in direction $3$. On the right the heavy sides determine the rectangle for $h_{13}$, and its arrows give $a_{121}z_{212}$ and $a_{111}z_{222}$ in \eqref{eq:rectangle}.}\label{fig:coordinates}
\end{figure}
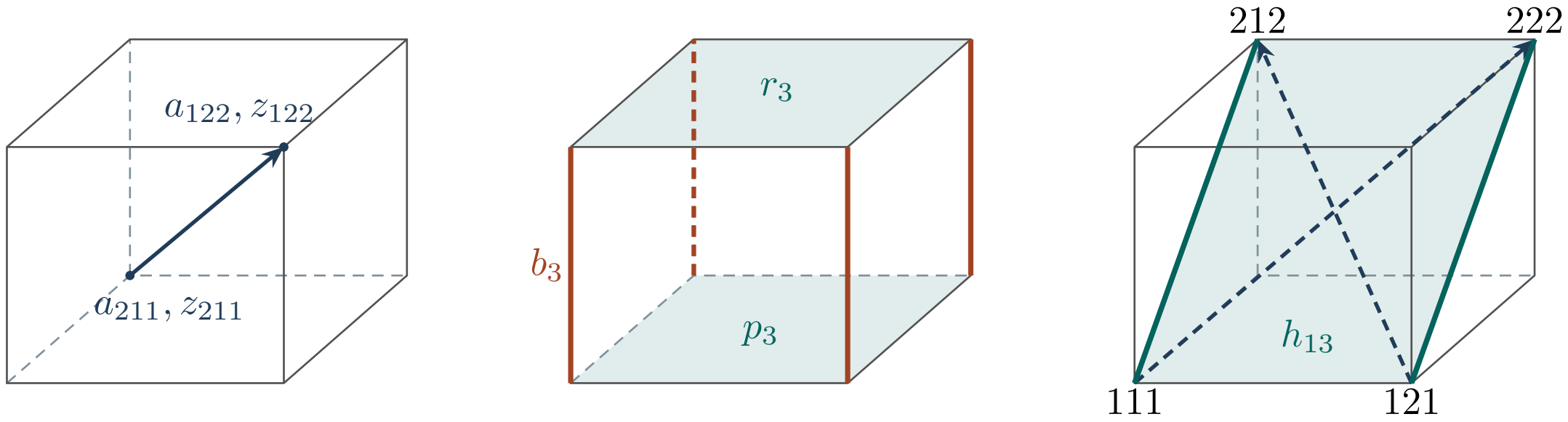

For $\{i,j,k\}=N$, consider the \emph{diagonal rectangle} cut out by equality of coordinates $i$ and $j$.
Its long sides are the two face diagonals along which both coordinates increase.
The two body diagonals in this rectangle, directed as in Figure~\ref{fig:coordinates}, give a formula for $h_{ij}$.
Indeed, we will prove in \eqref{eq:sort} that
\begin{equation}\label{eq:rectangle}
 h_{ij}=a_{\{k\}}z_{ij}-\sfA\sfZ .
\end{equation}

\subsection{One cluster and its five mutations}\label{sec:seedexample}
Consider the path $111\to121\to122\to222$. Mark the final square and choose the edge $112$--$122$. We obtain the cluster
\[ C_0=\{a_{121},b_3,h_{13},p_1,r_3\}. \]
Here are its five exchange products.
\begin{equation}\label{eq:example}
\renewcommand{\arraystretch}{1.16}
\begin{array}{@{}ccl@{}}
\toprule
x&x^\star & xx^\star\\
\midrule
a_{121} & z_{212} & a_{111}z_{222}+h_{13}\\
b_3 & b_1 & h_{13}+d\\
h_{13} & z_{122} & p_1 z_{222} b_3+d r_3 a_{121}\\
p_1 & r_1 & \big((h_{13}+d)^2+d b_3^2\big)/b_3^2\\
r_3 & p_3 & b_3^2+d\\
\bottomrule
\end{array}
\end{equation}
The first exchange is \eqref{eq:rectangle}.
The second expresses $h_{13}$ in terms of $b_1,b_3$ and $d$.
The fourth exchange illustrates the Laurent denominator in LP mutation.
The ordinary exchange polynomial for $p_1$ is $(h_{13}+d)^2+d b_3^2$.
Substituting $b_3=(h_{13}+d)/u$ for an indeterminate $u$ produces a factor $(h_{13}+d)^2$.
Dividing the polynomial by $b_3^2$ removes exactly this factor after substitution.

\subsection{Relation to earlier work}
Bhargava recovers Dirichlet composition by clearing the three entries next to a corner of value one \cite[Appendix]{Bhargava}.
Chinta and Nair characterize composition of projective cubes by trilinear identities involving auxiliary cubes \cite[Theorem~3.1]{CN}.
We use the cleared cube to parametrize integral points in a cluster chart.
We choose concordant forms in the proof of Theorem~\ref{thm:composition}, following the classical construction \cite[Lemma~1.10 and Theorem~1.12(a)]{Knapp}.
In Theorem~\ref{thm:reconstruction} we determine exactly which identity cubes support the three Gauss laws with the prescribed bound on mixed products.

Lam and Pylyavskyy relate linear LP algebras to nested collections on graphs \cite{LinearLP}.
A seed is \emph{linear} if its exchange polynomials have total degree at most one in the mutable variables.
Daisey proves finiteness up to seed equivalence in the presence of a linear seed \cite[Theorem~1.2]{Daisey}.
Every seed of the cube has a nonlinear exchange polynomial (Section~\ref{sec:lp}).
For another finite example of rank five, on the Cayley plane, see Daisey and Ducat \cite{DD}.
The straightening relations in Section~\ref{sec:straight} establish the integral basis before we verify the LP axioms.
For initial ideals in finite type cluster algebras, see Ilten, N\'ajera Ch\'avez and Treffinger \cite[Corollary~5.3.2]{INT}.
In Sections~\ref{sec:exchanges} and~\ref{sec:local} we use weighted matchings on two graphs both to compute the exchanges and to recover the cube entries in each chart.
Evaluating at a single point of each chart gives atomicity of the basis (Corollary~\ref{cor:atomic}).
Section~\ref{sec:localtorus} uses the supports of the exchanges to prove Theorem~\ref{thm:localtorus} and the six-variable test.

\section{Cubes and quadratic rings}\label{sec:cubes}
\subsection{The discriminant and the trace coordinates}
Let $u_0=\sfA a_N$ and $u_i=a_{\{i\}}a_{\{i\}^c}$. If $\{i,j,k\}=N$, expanding \eqref{eq:forms} gives
\begin{equation}\label{eq:slices}
 \begin{aligned}
 p_i&=a_{\{j\}}a_{\{k\}}-\sfA a_{jk},&
 r_i&=a_{ij}a_{ik}-a_{\{i\}}a_N,\\
 q_i&:=-2b_i=u_0+u_i-u_j-u_k .
 \end{aligned}
\end{equation}
The expression for $q_i^2-4p_i r_i$ is independent of $i$. In fact, writing $B$ even or odd according to its cardinality, we have
\[ D=\sum_{\ell=0}^3u_\ell^2-2\sum_{0\le \ell<m\le 3}u_\ell u_m+4\left(\prod_{B\ {\rm even}}a_B+\prod_{B\ {\rm odd}}a_B\right). \]
Differentiating in the two slices gives, for $i\notin B$,
\begin{equation}\label{eq:z}
 z_B=p_i a_{Bi}-b_i a_B,\qquad z_{Bi}=b_i a_{Bi}-r_i a_B .
\end{equation}
For example, if $i\notin B$, the derivatives of $q_i$ and $r_i$ with respect to $a_{B^c}$ are $(-1)^{|B|}a_B$ and $(-1)^{|B|+1}a_{Bi}$, respectively.
This proves the first identity by \eqref{eq:scale}.
The derivative in the other slice gives the second.

\subsection{The entry and the half-trace at a vertex}
We recall the part of Bhargava's correspondence that we need.
Suppose for now that the entries are integers and $D\ne0$.
Such a cube is called \emph{nondegenerate}.
Let $\epsilon\in\{0,1\}$ satisfy $D\equiv\epsilon\pmod 4$.
The quadratic ring of discriminant $D$ with its standard orientation is
\[ \bO_D=\Z[\tau],\qquad \tau^2-\epsilon\tau=(D-\epsilon^2)/4. \]
Here $(1,\tau)$ is an oriented basis.
In $K_D=\bO_D\otimes_\Z\Q$, conjugation sends $\tau$ to $\epsilon-\tau$.
We write $\Tr(w)=w+\bar w$ and $\Nm(w)=w\bar w$.
These formulas also cover the split case $K_D\simeq\Q\times\Q$.

A \emph{fractional ideal} is a full rank-two lattice in $K_D$ stable under $\bO_D$.
An orientation specifies a class of ordered bases under changes of determinant one.
For an oriented ideal $I$ we write $\Nm(I)$ for the signed determinant of an oriented basis in the basis $(1,\tau)$.
Three oriented ideals form a \emph{balanced triple} if
\[ I_1I_2I_3\subseteq \bO_D,\qquad \Nm(I_1)\Nm(I_2)\Nm(I_3)=1. \]
We use the equivalence given by $I_i\mapsto\kappa_i I_i$ with the induced orientations, where $\kappa_i\in K_D^\times$ and $\kappa_1\kappa_2\kappa_3=1$.
The product-one condition matters for noninvertible ideals \cite[Theorem~5.3 and Example~5.9(d)]{ODorney}.

Bhargava's correspondence \cite[Theorem~11 and its proof]{Bhargava}, with this convention for equivalence \cite[Theorem~1.1]{ODorney}, identifies the $\SL_2(\Z)^3$-orbits of cubes of discriminant $D$ with the equivalence classes of balanced triples.
The three groups change the bases in the three directions.
In particular, given our cube we can choose an oriented basis $(\alpha_i,\beta_i)$ of each $I_i$ so that
\begin{equation}\label{eq:products}
 w_B:=\prod_{i\notin B}\alpha_i\prod_{i\in B}\beta_i
       \ \in\ \Z+a_B\tau \qquad(B\subseteq N).
\end{equation}
Indeed, the $\tau$-coefficients give a representative of the orbit. Changing the oriented bases then gives the specified cube.

Let $\sigma=\tau-\epsilon/2$, so $\sigma^2=-d$ and $\bar\sigma=-\sigma$. We have
\begin{equation}\label{eq:pairing}
 \frac1{\Nm(I_i)}
 \begin{pmatrix}
 \bar\alpha_i\alpha_i&\bar\alpha_i\beta_i\\
 \bar\beta_i\alpha_i&\bar\beta_i\beta_i
 \end{pmatrix}
 =
 \begin{pmatrix}
 p_i & b_i+\sigma\\
 b_i-\sigma & r_i
 \end{pmatrix}.
\end{equation}
To see this, consider the bilinear form on $K_D$ that takes $(v,w)$ to the $\tau$-coefficient of $vw$.
Its matrix in the basis $(1,\tau)$ is $\left(\begin{smallmatrix}0&1\\1&\epsilon\end{smallmatrix}\right)$, of determinant $-1$.
Multiplying one input by $x\alpha_i-y\beta_i$ multiplies this determinant by $\Nm(x\alpha_i-y\beta_i)$.
Changing the two bases to those of $I_j,I_k$ and using balance gives
\[ Q_i(x,y)=\frac{\Nm(x\alpha_i-y\beta_i)}{\Nm(I_i)}. \]
For this norm formula see also \cite[Proposition~3.4]{CN}.
It determines the diagonal entries and the sum of the off-diagonal entries of \eqref{eq:pairing}.
Their difference follows from $\bar\alpha_i\beta_i-\bar\beta_i\alpha_i=2\sigma\Nm(I_i)$.

In particular, $p_i\beta_i=(b_i+\sigma)\alpha_i$ and $r_i\alpha_i=(b_i-\sigma)\beta_i$, in agreement with \cite[(20)]{Bhargava} for the middle coefficient $q_i=-2b_i$.
Comparing the coefficients of $\sigma$ in the corresponding products \eqref{eq:products} and using \eqref{eq:z}, we obtain
\begin{equation}\label{eq:w}
 w_B=z_B+\sigma a_B,\qquad \Tr(w_B)=2z_B.
\end{equation}
Thus the entry and the half-trace at a vertex determine the product there.
Its constant coefficient in the basis $(1,\tau)$ is $z_B-\epsilon a_B/2$, the corresponding entry of the companion cube in \cite[Proposition~3.3]{CN}.

\subsection{Polynomial identities}
The identities extend to the generic cube.
A polynomial vanishing on every nondegenerate integral cube vanishes identically, since its product with $D$ vanishes on $\Z^8$.
Thus we may work in the free quadratic $\RQ$-algebra $\RQ[\sigma]/(\sigma^2+d)$, with conjugation $\sigma\mapsto-\sigma$ and $w_B$ as in \eqref{eq:w}.
All identities obtained by comparing coordinates in the basis $(1,\sigma)$ hold even on the discriminant hypersurface.

For $J\subseteq N$ and a vertex $B$, write
\[ p_J=\prod_{i\in J}p_i,\qquad r_J=\prod_{i\in J}r_i,\qquad n_J(B)=p_{J\setminus B}r_{J\cap B}. \]
Thus $n_J(B)$ is the product of the face norms at $B$ in the directions in $J$.
Empty products equal one.
For $M\subseteq N$ define $c_M$ and $s_M$ by
\begin{equation}\label{eq:cs}
 g_M:=\prod_{i\in M}(b_i+\sigma)=c_M+\sigma s_M .
\end{equation}
In particular, $c_{\{i\}}=b_i$ and $c_{ij}=h_{ij}$. We use the following identities repeatedly.

\begin{lem}\label{lem:products}
Let $A=B\cap C$, $U=B\setminus C$, $V=C\setminus B$ and $J=N\setminus(U\cup V)$. Then
\begin{equation}\label{eq:tensor}
 w_Bw_C=w_Aw_{B\cup C},\qquad \bar w_Bw_C=n_J(A)\bar g_U g_V .
\end{equation}
For disjoint $A,M\subseteq N$ we also have
\begin{equation}\label{eq:transfer}
 p_M w_{AM}=g_M w_A,\qquad r_M w_A=\bar g_M w_{AM}.
\end{equation}
\end{lem}
\begin{proof}
In the first product of \eqref{eq:tensor} we simply regroup the six factors of \eqref{eq:products}.
In the second, use \eqref{eq:pairing} in each direction.
The signed ideal norms cancel by balance.
The two equations in \eqref{eq:transfer} follow by multiplying the corresponding identities for each pair $(\alpha_i,\beta_i)$.
\end{proof}

In particular, the coefficient of $1$ in $\bar w_Aw_{AM}$ gives
\begin{equation}\label{eq:polar}
 c_M n_{M^c}(A)=z_Az_{AM}+d a_Aa_{AM}\qquad (A\cap M=\mn).
\end{equation}
For $M=\mn$ this is the vertex norm identity.
For $M=N$ it allows us to write $c_N$ as a sum of two monomials.
We record both coordinates of $g_M$ in the form needed below.
\begin{equation}\label{eq:coords}
\begin{array}{c|cc}
 M & c_M & s_M\\ \hline
 \mn &1&0\\
 \{i\}&b_i&1\\
 ij&h_{ij}&b_i+b_j\\
 N&z_{\mn}z_N+d a_{\mn}a_N&h_{12}+h_{13}+h_{23}+2d
\end{array}
\end{equation}

\subsection{The integral model}
The coefficient of $\sfA a_N$ in $b_1$ is $-1/2$, so the normalized functions generate a strictly larger ring than $\Z[\mathbf a]$.
Only one extra generator is needed.
\begin{prop}\label{prop:integral}
The homomorphism sending $Y$ to $b_1$ gives an isomorphism
\begin{equation}\label{eq:Zmodel}
 \Z[\mathbf a,Y]\big/(2Y+q_1)\ \simeq\ \RZ ,
\end{equation}
where $Y$ is a further indeterminate.
The ring $\RZ$ is a unique factorization domain, and $\RZ[1/2]=\Z[1/2][\mathbf a]$.
An integral cube lifts to a $\Z$-point of $\operatorname{Spec}\RZ$ precisely when $D$ is divisible by $4$, and then the lift is unique.
\end{prop}
\begin{proof}
By \eqref{eq:slices} we have $b_i-b_j=u_j-u_i$.
Equations \eqref{eq:z} and \eqref{eq:scale} express the remaining generators using $b_1$ and the entries.
The relation $2Y+q_1$ is primitive, and after tensoring with $\Q$ it generates the kernel.
Gauss's lemma gives \eqref{eq:Zmodel}.
Inverting $2$ eliminates $Y$.
Modulo $2$ the relation becomes $u_0+u_1+u_2+u_3$.
This is linear in $a_N$ with relatively prime coefficients, so it is irreducible.
Thus $2$ is prime in $\RZ$.
Since $\RZ$ is Noetherian and $\RZ[1/2]$ is a unique factorization domain, Nagata's criterion \cite[Tag~0AFU]{Stacks} gives unique factorization in $\RZ$.
Finally, $q_1$ is even precisely when $D=q_1^2-4p_1r_1$ is divisible by $4$.
\end{proof}

\section{Composition in cluster coordinates}\label{sec:composition}
Fix an integer $d>0$ and take $\sigma=\mathrm i\sqrt d$, where $\mathrm i^2=-1$.
We write $\bO=\bO_{-4d}=\Z[\sigma]$.
Let $\Pic(\bO)$ be the group of invertible fractional ideals modulo principal fractional ideals.
We give each ideal the positive orientation.
By \eqref{eq:pairing} this is exactly the choice for which the associated forms are positive definite.
Every nonzero field element has positive norm, so multiplication by it preserves orientation.

Bhargava's Theorem~12 and the description of composition preceding it \cite[p.~236]{Bhargava} give
\begin{equation}\label{eq:pic}
 \Cd \simeq \{(C_1,C_2,C_3)\in\Pic(\bO)^3:C_1C_2C_3=1\}
 \simeq \Pic(\bO)^2 .
\end{equation}
The first map sends a cube class to the classes of its three positively oriented ideals, and the second forgets the last class.
The product is componentwise ideal multiplication.

\subsection{The ideal carried by a face}
Consider an integral cube with the indicated discriminant and positive definite forms, allowing imprimitive forms.
At a vertex $B$ let $v_i$ be the incident face norm in direction $i$.
We write $(s,t)$ for the ideal generated by $s,t$ in $\bO$ and associate to this face the ideal
\[ J_{i,B}=\begin{cases}(p_i,b_i+\sigma)& i\notin B,\\ (r_i,b_i-\sigma)& i\in B.\end{cases} \]
Let $H=\sum_{B\subseteq N}\Z w_B$. The eight basis products generate $I_1I_2I_3$, so $H$ is an integral ideal by balance.

\begin{prop}\label{prop:faceideals}
Each $J_{i,B}$ has index $v_i$ in $\bO$ and is a scalar multiple of $I_i$. At every vertex,
\begin{equation}\label{eq:idealvertex}
 J_{1,B}J_{2,B}J_{3,B}=(\bar w_B)H.
\end{equation}
The product on the left equals $(\bar w_B)$ at one vertex, equivalently at every vertex, precisely when the cube is projective.
If $\gcd(v_i,a_B)=1$, then $J_{i,B}=(v_i,\bar w_B)$.
\end{prop}
\begin{proof}
Let $\gamma_i$ be $\alpha_i$ or $\beta_i$ according as $i\notin B$ or $i\in B$.
By \eqref{eq:pairing}, the lattice $(v_i/\gamma_i)I_i$ has as basis the two generators of $J_{i,B}$, up to order.
Its index is $v_i$.
Multiplying gives \eqref{eq:idealvertex} since $\prod_i v_i=w_B\bar w_B$ and $\prod_i \gamma_i=w_B$.

Write $J=(p_i,b_i+\sigma)$ and $g_i=\gcd(p_i,2b_i,r_i)$.
Expanding the product gives $J\bar J=p_i(g_i,b_i+\sigma)$.
If $g_i=1$ then $J$ is invertible and $I_i\bar I_i=\Nm(I_i)\bO$ by the scaling formula just proved.
If $g_i>1$, then $(b_i+\sigma)/g_i$ preserves $J$ since $(b_i+\sigma)^2=2b_i(b_i+\sigma)-p_ir_i$.
This element lies outside $\bO$, whereas any element preserving an invertible ideal belongs to $\bO$, as we see by multiplying by the inverse ideal.
Thus projectivity is equivalent to invertibility of all three ideals.
In that case $H\bar H=\bO$ by balance and hence $H=\bO$.
Conversely $H=\bO$ gives an inverse for each $I_i$.
Finally \eqref{eq:z} gives $\bar w_B\equiv-a_B(b_i+\sigma)\pmod{p_i}$ if $i\notin B$ and $\bar w_B\equiv a_B(b_i-\sigma)\pmod{r_i}$ otherwise.
This gives the last assertion.
\end{proof}

When the mark is the vertex $B$, the pair $v_i,v_j$ occurs in a chart containing $a_B,z_B$, one of which may be frozen.
For a projective cube, keeping $v_i$ fixed gives the ideal identity and its norm
\begin{equation}\label{eq:idealflip}
 J_{j,B}J_{k,B}=(\bar w_B)J_{i,B}^{-1},
 \qquad v_jv_k=\frac{z_B^2+d a_B^2}{v_i},\qquad \{i,j,k\}=N.
\end{equation}
The second equation is exactly the mutation $v_j\ex v_k$ of Section~\ref{sec:boundary}.
It computes a representative norm for the class $([J_{i,B}][J_{j,B}])^{-1}$.
Changing the face in a fixed direction also has an ideal interpretation.
For $i\notin B$ one has $J_{i,Bi}=((b_i-\sigma)/p_i)J_{i,B}$, whose norm relation is $p_i r_i=b_i^2+d$.

\subsection{A cluster with a corner of value one}
Take the path with steps $1,2,3$ and mark $\mn$.
One cluster, with the frozen functions omitted, is
\[ z_{\mn},\quad z_{\{1\}},\quad z_{12},\quad p_1,\quad p_2 . \]
Specialize $\sfA=1$ and $z_{\mn}=m>0$ with $m$ integral.
Write $L=m^2+d$.
By \eqref{eq:idealflip} the missing norm is $p_3=L/(p_1p_2)$, an identity valid also for imprimitive forms by \eqref{eq:polar}.
For $s\mid L$, $s>0$, write $J_m(s)=(s,m-\sigma)$.
The three ideals at this corner are $J_m(p_i)$.

\begin{prop}\label{prop:corner}
As $\sfZ$ varies, the pairs $(p_1,p_2)$ on positive integral cubes with this corner are exactly the pairs of positive integers with $p_1p_2\mid L$.
Two such cubes give the same pair if and only if they differ by integral \emph{shears} adding multiples of the first slice to the second in each direction.
The cube is projective precisely when
\begin{equation}\label{eq:primitive}
 \gcd(p_i,2m,L/p_i)=1\qquad(i=1,2,3).
\end{equation}
In that case its image in $\Pic(\bO)^2$ is $([J_m(p_1)],[J_m(p_2)])$.
\end{prop}
\begin{proof}
The shears $\beta_i\mapsto\beta_i+t_i\alpha_i$ preserve $m,p_1,p_2,p_3$ and add $t_i$ to $a_{\{i\}}$.
Clear the three singleton entries as in \cite[Appendix, (39)--(41)]{Bhargava}.
Equations \eqref{eq:slices} and \eqref{eq:z} determine the resulting cube uniquely,
\[ a_{\mn}=1,\qquad a_{\{i\}}=0,\qquad a_{ij}=-p_k,\qquad a_N=2m\qquad(\{i,j,k\}=N). \]
Conversely any factorization $L=p_1p_2p_3$ gives this integral cube, with forms $p_i x^2+2mxy+(L/p_i)y^2$.
This proves \eqref{eq:primitive} since changes of basis preserve primitivity.
Proposition~\ref{prop:faceideals} identifies the classes.

Apply arbitrary integral shears to the cleared cube.
The resulting singleton entries are $t_i$, and \eqref{eq:z} and \eqref{eq:transfer} give
\begin{equation}\label{eq:shear}
 b_i=p_i t_i-m,\qquad w_B=(m+\sigma)\prod_{i\in B}\frac{b_i+\sigma}{p_i}.
\end{equation}
For large positive $t_i$ the arguments of $b_i+\sigma$ are positive and arbitrarily small.
All $w_B$ lie in the open first quadrant once
\begin{equation}\label{eq:pos}
 b_i>0\quad(i=1,2,3),\qquad
 \arg(m+\sigma)+\sum_i\arg(b_i+\sigma)<\pi/2.
\end{equation}
The real parts $h_{ij}$ of $(b_i+\sigma)(b_j+\sigma)$ are then positive too.
Conversely positivity implies \eqref{eq:pos} since the sum of the four arguments lies in $(0,2\pi)$ and $w_N$ is in the first quadrant.
\end{proof}

In particular, the number of shear classes at fixed $m,d$ is $\prod_{\ell^e\parallel L}\binom{e+2}{2}$, where $\ell^e\parallel L$ means that $\ell$ is prime and $e$ is its exact positive exponent in $L$.
Indeed, we distribute each exponent among three factors.
To count shear classes of projective cubes we replace the factor $\binom{e+2}{2}$ by $3$ whenever $\ell\mid2m$.
In that case \eqref{eq:primitive} requires the whole prime power to occur in a single factor.

There is also an exact measure of the failure of \eqref{eq:idealflip} for imprimitive forms.
The ideal $H$ of \eqref{eq:idealvertex} is unchanged by shears and is generated by $m+\sigma$, the three products $p_ip_j$ with $i<j$, the three $p_i(m-\sigma)$ and $(m-\sigma)^2$.
Indeed these are the generators of $\prod_i J_m(p_i)$ divided by $m-\sigma$.
Reduction modulo $m+\sigma$ identifies the quotient of $\bO$ with $\Z/L\Z$ by $\sigma\mapsto-m$, so
\[ [\bO:H]=\gcd\bigl(p_1p_2,p_1p_3,p_2p_3,2mp_1,2mp_2,2mp_3,4m^2\bigr). \]
For example, $d=3$, $m=1$ and $(p_1,p_2,p_3)=(2,2,1)$ give index two.
The numerical exchange still holds, while the ideal product in \eqref{eq:idealvertex} is strictly smaller than $(\bar w_B)$.

\subsection{Multiplication in one frozen fibre}
For fixed $m,d$, choose positive integers $b_i$ satisfying \eqref{eq:pos}.
For $u,v>0$ define $X(u,v)$ by \eqref{eq:shear} with
\[ p_1=u,\qquad p_2=v,\qquad p_3=L/(uv). \]
We allow real $u,v$ for the moment. The shears then have real parameters, and the same formulas hold by polynomiality.
Since $w_N=\prod_i(b_i+\sigma)/(m-\sigma)$, all these cubes have the same frozen values.
Write $E=X(1,1)$.

\begin{lem}\label{lem:characters}
For every $f\in\V$, the ratio $f(X(u,v))/f(E)$ is a Laurent monomial in $u,v$ with coefficient one.
Consequently for all $u,v,u',v'>0$ we have
\begin{equation}\label{eq:toruslaw}
 f(X(uu',vv'))f(E)=f(X(u,v))f(X(u',v')).
\end{equation}
\end{lem}
\begin{proof}
Set $(\lambda_1,\lambda_2,\lambda_3)=(u,v,(uv)^{-1})$ and $\lambda_B=\prod_{i\in B}\lambda_i$.
Using \eqref{eq:shear} and $p_i r_i=b_i^2+d$ gives all the ratios,
\[
\begin{array}{c|cccc}
 f & a_B,\ z_B & p_i & r_i & b_i,\ h_{ij},\ d\\ \hline
 f(X(u,v))/f(E) & \lambda_B^{-1} &\lambda_i &\lambda_i^{-1}&1 .
\end{array}
\]
Each is multiplicative in the pair $(u,v)$.
\end{proof}

These monomials are \emph{characters} of the two-dimensional torus $\prod_i\lambda_i=1$ acting on cube entries by $a_B\mapsto\lambda_B^{-1}a_B$.
Indeed \eqref{eq:slices} and \eqref{eq:z} give the same scaling on the entire space of cubes.
In every cluster the two face norms recover two distinct $\lambda_i$ up to inversion, hence both torus coordinates.
Thus mutation commutes with the multiplication in \eqref{eq:toruslaw}.

Equation~\eqref{eq:toruslaw} realizes normalized multiplication with base point $E$.
The requirement that this operation be independent of the cluster forces this torus orbit.

\begin{prop}\label{prop:rigidity}
Fix a positive real cube $E$.
For a positive real cube $X$ with the same frozen values, the following are equivalent.
\begin{enumerate}
\item There is a positive real cube $Y$ with $f(E)f(Y)=f(X)^2$ for all $f\in\V$.
\item Squaring the five coordinates of $X$ and dividing by the corresponding coordinates of $E$, with frozen values unchanged, gives the same cube in every cluster chart.
\item The four functions $z_{\mn},b_1,b_2,b_3$ have the same values on $X$ and $E$.
\item $X\in T(E)$.
\end{enumerate}
Thus $T(E)$ is the largest family of positive cubes in the frozen fibre of $E$ that contains $E$ and on which normalized multiplication is independent of the cluster.
\end{prop}
\begin{proof}
Every mutable variable occurs in some cluster, and positive coordinates in any chart determine a unique positive real cube by \eqref{eq:local} and Corollary~\ref{cor:positive}.
Thus (i) and (ii) are equivalent.
For (i) let $e,x,y$ be the values of any one of the four functions in (iii) on $E,X,Y$.
Then $ey=x^2$.
For $b_i$ take $\delta=d$, and for $z_{\mn}$ take $\delta=d\sfA^2$.
Applying (i) to the factors on the left of $p_ir_i=b_i^2+d$ or $p_1p_2p_3=z_{\mn}^2+d\sfA^2$ gives
\[ (e^2+\delta)(y^2+\delta)=(x^2+\delta)^2,\qquad\text{hence}\qquad \delta(e-y)^2=0. \]
Positivity gives $e=x=y$, proving (iii).

Under (iii) the ratios $\lambda_i=p_i(X)/p_i(E)$ have product one.
In \eqref{eq:transfer} the right side of $p_B w_B=g_B w_{\mn}$ is the same for both cubes, since $g_B=\prod_{i\in B}(b_i+\sigma)$.
Thus $w_B(X)=w_B(E)/\lambda_B$, which gives (iv) on comparing coefficients of $\sigma$.
The character formulas now give (i) by squaring the $\lambda_i$.
They also give the normalized product of any two points of $T(E)$ by multiplying their triples of ratios.
\end{proof}

\begin{prop}\label{prop:partial}
Fix positive integers $b_i$ satisfying \eqref{eq:pos}.
The cube $X(u,v)$ is integral precisely when $u,v$ are positive integers, $uv\mid L$ and $p_i\mid m+b_i$ for all $i$.
For two such points $X(u,v),X(u',v')$ the product $X(uu',vv')$ is integral exactly when
\[ uvu'v'\mid L,\qquad uu'\mid m+b_1,\qquad vv'\mid m+b_2 . \]
If both factors are projective and these divisibilities hold, the product is projective and
\[ [X(uu',vv')]=[X(u,v)]\,[X(u',v')]\quad\text{in }\Cd . \]
\end{prop}
\begin{proof}
Integrality forces each $p_i$ and each singleton entry $t_i=(m+b_i)/p_i$ to be integral.
Conversely these conditions suffice by \eqref{eq:shear} and the cleared cube.
The third norm of the product divides the third norm of each factor, so the corresponding shear is integral when $uvu'v'\mid L$.
If a prime dividing $2m$ divides $L$, its full power in $L$ must be assigned to one of the three norms of each factor by \eqref{eq:primitive}.
The condition $uvu'v'\mid L$ allows that power at most once among $u,v,u',v'$.
Thus the entire prime power divides just one of the three norms of the product, which proves projectivity.

Write $\eta=m-\sigma$.
For positive integers $s,t$ with $st\mid L$ and $\gcd(s,t,2m)=1$ we have
\begin{equation}\label{eq:dirichlet}
 J_m(s)J_m(t)=(st,s\eta,t\eta,\eta^2)=(st,\eta)=J_m(st).
\end{equation}
Indeed $\eta^2=2m\eta-L$, so the middle generators together with $st$ give $\eta$ by B\'ezout's identity.
The preceding prime-power argument gives the coprimality for $(s,t)=(u,u')$ and $(v,v')$.
Now use Proposition~\ref{prop:corner} and \eqref{eq:pic}.
\end{proof}

For projective cubes satisfying the divisibilities in Proposition~\ref{prop:partial}, there is a third ideal identity as well.
If $J_i,J_i'$ are the corner ideals of the two factors, then the third ideal of the product is $(m-\sigma)^{-1}J_3J_3'$ by \eqref{eq:idealvertex} and \eqref{eq:dirichlet}.
Its index is $L/(uu'vv')$, the value obtained by exchanging the second face norm in the corner chart.
This connects the product of two triples to the single exchange in \eqref{eq:idealflip}.

To include all factorizations of $L$ at once, choose
\begin{equation}\label{eq:common}
 b_1=b_2=b_3=4L-m .
\end{equation}
The shears $t_i=4L/p_i$ are integral for every positive integral factorization.
To check \eqref{eq:pos}, write $b=4L-m>3L$ and use
\[ 3\arctan(\sqrt d/b)<3\sqrt d/b<m\sqrt d/L\le\arctan(m/\sqrt d). \]
The last inequality follows by integrating $1/(1+x^2)$ from $0$ to $m/\sqrt d$.

\subsection{Simultaneous representatives}
We use the following form of the classical prime avoidance argument for binary quadratic forms.
\begin{lem}\label{lem:avoid}
For any $C\in\Pic(\bO)$ and any positive integer $M$, there are $q>0$ and $b\in\Z$ with $\gcd(q,M)=1$, $q\mid b^2+d$ and $[(q,b+\sigma)]=C$.
\end{lem}
\begin{proof}
Take a cube corresponding to $(C,1,C^{-1})$ in \eqref{eq:pic}.
By \cite[Lemma~1.10]{Knapp}, there is a primitive vector $(x,y)$ for which $q=Q_1(x,y)$ is prime to $M$.
Choose a matrix in $\SL_2(\Z)$ with first row $(x,-y)$ and apply it in direction $1$.
By \eqref{eq:forms} the new leading coefficient is $q$, so Proposition~\ref{prop:faceideals} gives the claim.
\end{proof}

\begin{proof}[Proof of Theorem~\ref{thm:composition}]
Fix a bound $k\ge2$ on the length of a product.
We first recall why $\Pic(\bO)$ is finite.
Indeed, a positive definite primitive form of discriminant $-4d$ can be written as $p x^2-2bxy+r y^2$ with $2|b|\le p\le r$ by taking a shortest nonzero vector first and adjusting the second by a multiple of the first.
Then $3p^2\le4d$, so only finitely many $(p,b)$ occur, and Proposition~\ref{prop:faceideals} recovers every class from such a pair.

For each class $C$ choose $(q_C,b_C+\sigma)$ by Lemma~\ref{lem:avoid}, avoiding the primes dividing $2d$ and all previously chosen norms.
Take $q_1=1$ for the identity.
Choose a positive $m$ simultaneously satisfying
\[ m\equiv-b_C\pmod{q_C},\qquad m^2+d\equiv0\pmod{q_C^{\,2k}}\quad\text{for every } C . \]
For each prime $\ell\mid q_C$ the derivative $2m$ is nonzero modulo $\ell$ at the given root.
A root modulo $\ell^a$ therefore lifts to a root modulo $\ell^{a+1}$ by adding a suitable multiple of $\ell^a$.
The moduli for distinct classes are coprime, so the Chinese remainder theorem gives the required $m$.

Use \eqref{eq:common} for this $m$.
For $g=(C,C')$ in the last group of \eqref{eq:pic}, choose $X_g=X(q_C,q_{C'})$.
It is projective since all primes of $L$ dividing $2m$ occur wholly in its third norm.
Its first two ideals represent $C,C'$ by the congruences.
For $r\le k$ chosen points, each $q_C$ occurs at most $2k$ times among the first two norms, so the product of all $2r$ norms divides $L$.
We may thus apply Proposition~\ref{prop:partial} successively.
Lemma~\ref{lem:characters} gives \eqref{eq:law} and its $r$-factor version.
The two face norms in any cluster determine the product in this family.
Uniqueness among all positive cubes also follows from the Laurent expansions of Theorem~\ref{thm:main}, proved independently below.
\end{proof}

One cannot in general require $Y=X_{gh}$.
Otherwise for each $f\in\V$ the map $g\mapsto f(X_g)/f(E)$ would be a homomorphism from the finite group $\Cd$ to the positive reals under multiplication.
Every such homomorphism is trivial.
Taking $f$ to be each cube entry in turn would force all representatives to coincide.

\begin{example}[Discriminant $-20$]\label{ex:compose}
Take $d=m=5$, so $L=30$.
For this example it suffices to take $(b_1,b_2,b_3)=(5,7,25)$.
The four factorizations below have integral shears by \eqref{eq:shear}.
They all give $w_N=60+78\sigma$, so \eqref{eq:pos} holds.
The first five numerical columns give one cluster, and the last shows the exchange $p_2\ex p_3$.
\[
\begin{array}{c|rrrrr|r}
 &z_{\mn}&z_{\{1\}}&z_{12}&p_1&p_2&p_3\\ \hline
 E=X(1,1)&5&20&90&1&1&30\\
 X(2,1)&5&10&45&2&1&15\\
 X(1,3)&5&20&30&1&3&10\\
 X(2,3)&5&10&15&2&3&5
\end{array}
\]
The ideals $J_5(2)$ and $J_5(3)$ are nonprincipal, since neither $2$ nor $3$ is represented by $x^2+5y^2$.
Their product is $(1+\sigma)$, as $1+\sigma$ lies in both coprime ideals and has norm six.
Thus the two middle cubes have a nontrivial class in different components of \eqref{eq:pic}.
Their product has third ideal $J_5(5)=(\sigma)$.
In the original chart \eqref{eq:law} gives $z_{12}=45\cdot30/90=15$.
After mutation it gives $p_3=15\cdot10/30=5$, in agreement with $p_3=(5^2+5)/(2\cdot3)$.
Squaring $X(2,1)$ by the same formula would give $p_3=30/4$.
To represent that product integrally we must change the choice of representatives.

For a simultaneous choice at the same discriminant, the bound $3p^2\le20$ above gives $p=1$ or $2$.
For $p=2$ we have $b=\pm1$ after reduction, and both give the same ideal.
Thus $\Pic(\bO)$ has two classes.
Take $m=20$, so $L=405=3^4\cdot5$, and use \eqref{eq:common}.
The ideal $J_{20}(3)$ is nonprincipal.
The four cubes $X(u,v)$ with $u,v\in\{1,3\}$ therefore represent the entire group $\mathcal C_5$ and admit all pairwise products.
For instance $X(3,3)$ squares to $X(9,9)$, a representative of the identity distinct from $E$.
\end{example}

\subsection{Corner boundaries and Gauss composition}\label{sec:gauss}
We first characterize the choices of frozen functions coming from opposite corners.
We then fix two such boundaries on the orbit through the identity representative in Theorem~\ref{thm:composition} and recover a copy of the Gauss class group.

\para{Changes of bases}
We write the original boundary as $\F_{\mn}=(\sfA,\sfZ,d)$ and use this order for $\F$.
For $g=(g_1,g_2,g_3)\in\SL_2(\Z)^3$, let $g_i$ act on the column $(\alpha_i,\beta_i)^{\mathsf t}$ and write $g^*f(X)=f(gX)$.
By \eqref{eq:products} and \eqref{eq:w}, both arrays $(a_B)$ and $(z_B)$ transform by $g_1\otimes g_2\otimes g_3$.
This follows by expanding the products in the new bases and comparing the two coefficients.
These identities hold on the generic cube by polynomiality.
The discriminant is fixed, and by \eqref{eq:pairing} a matrix with rows $(s,t),(u,v)$ in direction $i$ sends $b_i$ to $su p_i+(sv+tu)b_i+tv r_i$.
Thus $g^*$ and its inverse preserve $\RZ$ by Proposition~\ref{prop:integral}.
Transporting the seeds of Theorem~\ref{thm:main} gives an LP structure on the same ring with boundary $g^*\F$.

Let $U$ be the product of the three lower unitriangular groups over $\Q$.
In direction $i$ these act by $\beta_i\mapsto\beta_i+t\alpha_i$, fixing $\alpha_i$.
In particular $\sfA,z_{\mn},p_1,p_2,p_3,d$ are $U$-invariant.
For their relation $p_1p_2p_3=z_{\mn}^2+d\sfA^2$, compare \eqref{eq:polar} with \cite[Proposition~9.3(2), arXiv version]{FeiKron}.
Let $W=(S_2)^3$ permute the two basis vectors independently in each direction.
For $B\subseteq N$ lift the swaps in $B$ to the signed interchange $\iota_B$ taking $(\alpha_i,\beta_i)$ to $(\beta_i,-\alpha_i)$ for $i\in B$ and leaving the other pairs fixed.
We say that $f$ is \emph{$U$-invariant up to $W$} if $\iota_B^*f$ is $U$-invariant for some $B\subseteq N$.
The choice of $B$ may depend on the function.
For this test it suffices to use integral parameters in $U$, by polynomiality.

\begin{prop}[The eight corner boundaries]\label{prop:cornerboundaries}
For $g\in\SL_2(\Z)^3$, every component of $g^*\F$ is $U$-invariant up to $W$ if and only if each $g_i$ is a signed permutation matrix.
The resulting triples are exactly
\begin{equation}\label{eq:cornerboundaries}
 \bigl(\varepsilon a_B,\ \varepsilon(-1)^{|B|}z_{B^c},\ d\bigr),
 \qquad B\subseteq N,\quad \varepsilon\in\{1,-1\}.
\end{equation}
Up to units these give eight distinct boundaries, one for each ordered pair of opposite corners.
\end{prop}
\begin{proof}
Within each of the arrays $(a_T)$ and $(z_T)$ the eight functions are linearly independent over $\Q$.
The entries are independent indeterminates.
For the half-traces, the formula for $D$ in Section~\ref{sec:cubes} and \eqref{eq:scale} show that $a_T^2a_{T^c}$ occurs in $z_T$ with coefficient $(-1)^{|T|}/2$ and in no other $z$.

Write $f_T$ for either array.
In direction $i$ the lower unitriangular group fixes $f_T$ for $i\notin T$ and sends $f_{Ti}$ to $f_{Ti}+t f_T$.
By independence, an invariant linear combination has zero coefficient at every index containing $i$.
Intersecting over all three directions gives precisely the line $\Q f_{\mn}$.
Since $\iota_B^*f_T=(-1)^{|B\cap T|}f_{B\triangle T}$, where $\triangle$ denotes symmetric difference, the lines invariant up to $W$ are exactly the eight coordinate lines.

Let $\ell_i,m_i$ be the two rows of $g_i$.
The coefficient tensors of $g^*\sfA$ and $g^*\sfZ$ in the respective arrays are $\bigotimes_i\ell_i$ and $\bigotimes_i m_i$.
The nonzero positions of a pure tensor are the Cartesian product of the nonzero positions in its factors.
Thus each row must have just one nonzero entry.
Determinant one forces the two entries to occupy different columns and to be units in $\Z$.
It follows that $g$ is $\iota_B$ up to multiplication by $-I$ in some factors.
Each such factor negates both arrays, giving \eqref{eq:cornerboundaries}.
Conversely all these triples occur and satisfy the condition, since $d$ is fixed by the whole group.
The eight choices are distinct even as coefficient rings, since their degree-one parts are generated by different entries $a_B$.
\end{proof}

Taking $\varepsilon=1$ recovers the corner boundaries $\F_B=\iota_B^*\F$ of the introduction.
The two functions $a_B$ and $z_{B^c}$ require complementary interchanges to become $U$-invariant.
No single interchange works for both.

\para{Fixing two corner boundaries}
Use $X=X(u,v)$ and $E=X(1,1)$ from Lemma~\ref{lem:characters}.
We impose positivity on the original functions in $\V$.
In the other corner charts we use signed values, since reversing direction $i$ negates $b_i$.
Every transported function is nonzero on the positive torus orbit and its ratio at $X$ and $E$ is a character of the torus.
Indeed, reversal permutes the entries and half-traces up to sign and interchanges the two face norms in each reversed direction.
The $b_i$ and $d$ are constant on the orbit, and each $h_{ij}$ becomes either $h_{ij}$ or $-b_i b_j-d$.
Consequently \eqref{eq:toruslaw} holds for the functions of every corner chart.

Fixing a boundary means requiring each of its functions to have its value at $E$.
The original boundary is fixed on the entire orbit.
Write $(\lambda_1,\lambda_2,\lambda_3)=(u,v,(uv)^{-1})$ and $\lambda_B=\prod_{i\in B}\lambda_i$.
The two nonconstant coordinates of a boundary on a different diagonal satisfy
\begin{equation}\label{eq:boundaryratios}
 \frac{a_B(X)}{a_B(E)}=\lambda_B^{-1},\qquad
 \frac{z_{B^c}(X)}{z_{B^c}(E)}=\lambda_B .
\end{equation}
Thus reversing the orientation of a diagonal imposes the same constraint.
For a diagonal with ends $\{i\}$ and $N\setminus\{i\}$ the constraint is $\lambda_i=1$.
Fixing three distinct diagonals, including the original one, leaves just $E$.

\para{The Gauss class group}
Before choosing $E$ in Theorem~\ref{thm:composition}, number the directions so that the second diagonal has ends $\{1\}$ and $\{2,3\}$.
Thus $p_1(E)=p_2(E)=1$ and $p_3(E)=L$.
Use \eqref{eq:common} and fix the two corner boundaries
\[ \F_{\mn}=(a_{\mn},z_N,d),\qquad \F_{\{1\}}=(a_{\{1\}},-z_{23},d) \]
at their values at $E$.
Write $P_s=X(1,s)$ for $s>0$.
For a positive divisor $s$ of $L=m^2+d$ write
\[ F_s(x,y)=s x^2+2mxy+(L/s)y^2. \]

\begin{theorem}[Gauss composition on two corner boundaries]\label{thm:gauss}
Among positive real cubes with these two boundaries fixed, the normalized square based at $E$ agrees in every chart of the original LP algebra exactly on the family $P_s$, $s>0$.
Its projective integral points are those with $s\mid L$ and $\gcd(s,2m,L/s)=1$.
They represent classes in the subgroup
\[ \{(1,C,C^{-1}):C\in\Pic(\bO)\}\ \subseteq\ \Cd . \]
Projection to the second form identifies this subgroup with the Gauss class group of primitive positive definite forms of discriminant $-4d$.

For any two such points $P_s,P_t$, normalized multiplication in every chart of either corner structure gives $P_{st}$.
This point is integral exactly when $st\mid L$. In that case it is projective and
\begin{equation}\label{eq:gausslaw}
 [F_s]\,[F_t]=[F_{st}],\qquad [F_{L/s}]=[F_s]^{-1}.
\end{equation}
With $m$ chosen as in the proof of Theorem~\ref{thm:composition}, the points exhaust the subgroup up to $\SL_2(\Z)^3$-equivalence and every pair of form classes admits representatives with $st\mid L$.
\end{theorem}

\begin{proof}
By Proposition~\ref{prop:rigidity}, agreement of squares on the original frozen fibre is equivalent to membership in the orbit $X(u,v)$.
On this orbit \eqref{eq:boundaryratios} makes the second boundary condition equivalent to $u=1$, or $p_1=1$.
By Propositions~\ref{prop:corner} and~\ref{prop:partial} the stated divisibility and primitivity conditions are necessary and sufficient.
The three face norms at $\mn$ of $P_s$ are $1,s,L/s$.
The first corner ideal is $\bO$ and the second is $J_m(s)=(s,m-\sigma)$.
The third has the inverse class by \eqref{eq:idealvertex}.
This proves containment in the subgroup.

For the identification with forms, write $\eta=m-\sigma$.
For the positively oriented basis $(\alpha,\beta)=(s,-\eta)$ of $J_m(s)$, our convention in \eqref{eq:forms} gives
\[ \Nm(\alpha x-\beta y)/s=\Nm(sx+\eta y)/s=F_s(x,y). \]
This is also the second slice form after clearing the singleton entries in Proposition~\ref{prop:corner}.
Thus under the form--ideal correspondence of \cite[Theorems~10 and~12]{Bhargava}, $[F_s]$ corresponds to $[J_m(s)]$.
The third form is properly equivalent to $F_{L/s}$.

The exchange $p_2\ex p_3$ gives the same ideal identity at both corners.
Indeed, passing from $\mn$ to $\{1\}$ leaves the second and third ideals unchanged.
Since $p_1=1$, we have $w_{\{1\}}=(b_1+\sigma)w_{\mn}$ and $r_1=b_1^2+d$, so $J_{1,\{1\}}=(b_1-\sigma)$.
The factor $b_1-\sigma$ in $\bar w_{\{1\}}$ therefore cancels in \eqref{eq:idealflip}.
At both vertices we obtain $J_m(s)J_m(L/s)=(\eta)$, proving the inverse formula in \eqref{eq:gausslaw}.
Taking norms gives
\[ p_2p_3=\frac{z_{\mn}^2+d a_{\mn}^2}{p_1}=\frac{z_{\{1\}}^2+d a_{\{1\}}^2}{r_1}=L . \]

By the character formulas, $f(P_{st})f(E)=f(P_s)f(P_t)$ for every variable $f$ of either LP algebra, including the frozen variables.
Both boundaries stay fixed, and the nonzero coordinates in any one chart determine the point by Theorem~\ref{thm:main} and its transport by $\iota_{\{1\}}$.
Suppose $st\mid L$. Any prime dividing $s,t,2m$ would divide $s,2m,L/s$, contrary to primitivity.
Hence \eqref{eq:dirichlet} gives $J_m(s)J_m(t)=J_m(st)$, proving the product formula.
Explicitly, for indeterminates $x,y,x',y'$ set
\[ U_0=xx'-\frac{L}{st}yy',\qquad V_0=sxy'+tx'y+2myy' . \]
The identity $\eta^2=2m\eta-L$ gives
$(sx+\eta y)(tx'+\eta y')=stU_0+\eta V_0$.
Taking norms yields
\[ F_s(x,y)F_t(x',y')=F_{st}(U_0,V_0). \]
This is Dirichlet's rule for Gauss composition in these coordinates \cite[Appendix, (40)--(41)]{Bhargava}.
For the corresponding bilinear substitution see also \cite[(2.3) and p.~289]{BS}.

Finally choose $m$ and the $q_C$ as in the proof of Theorem~\ref{thm:composition} with $k\ge2$. For any $C,C'\in\Pic(\bO)$ take $s=q_C$ and $t=q_{C'}$.
Then $[J_m(s)]=C$, $[J_m(t)]=C'$ and $st\mid L$, even when $C=C'$.
This proves surjectivity and realizes every product on the same two fixed boundaries.
The ideal identity shows that the class of the product is independent of these choices.
\end{proof}

\begin{example}
In the first part of Example~\ref{ex:compose} the two boundaries on $X(u,v)$ are
\[ \F_{\mn}(X)=(1,60,5),\qquad \F_{\{1\}}(X)=(10/u,-23u,5). \]
Fixing the latter at $(10,-23,5)$ selects $E$ and $X(1,3)$ among the four points in the table.
Their classes exhaust the Gauss subgroup, but $3^2\nmid30$.
For the simultaneous choice $m=20$ in that example, $L=405$ and $P_3$ squares to $P_9$ with both boundaries fixed.
Here $J_{20}(3)$ is nonprincipal and $J_{20}(9)=(2-\sigma)$ since $20-\sigma\equiv2-\sigma\pmod9$ and $\Nm(2-\sigma)=9$.
Thus the square represents the principal form class even though $P_9\ne E$.
\end{example}

\begin{example}[Distinct inverse classes]
Take $d=14$, $m=2$ and $L=18$, with $b_i=70$ as in \eqref{eq:common}.
On $P_3$ the exchange $p_2\ex p_3$ pairs $F_3$ with $F_6$.
The square of $P_3$ is $P_9$, since $3^2\mid18$.
The class of $F_9$ is nontrivial.
Indeed a generator of $J_2(9)$ would have norm nine, and the only solutions of $x^2+14y^2=9$ are $(\pm3,0)$.
But $2-\sigma\in J_2(9)$ does not belong to $(3)$.
Thus $[F_3]^2\ne1$, so the two inverse classes in this exchange are distinct.
\end{example}

\begin{remark}
A positive shear $\beta_i\mapsto\beta_i+\nu\alpha_i$ with $\nu\in\Z_{>0}$ preserves positivity.
Indeed $w_{Ti}$ becomes $w_{Ti}+\nu w_T$ for $i\notin T$, and replacing $b_i$ by $b_i+\nu p_i$ increases $r_i$ and the $h_{ij}$.
The new frozen function $z_N+\nu z_{N\setminus\{i\}}$ lies on no coordinate line in the span of the $z_T$, so it fails the condition of Proposition~\ref{prop:cornerboundaries}.
\end{remark}

\subsection{Reconstructing Bhargava composition from three Gauss laws}\label{sec:reconstruction}
At the identity $X(1,1)$ of Section~\ref{sec:gauss}, fixing $\F_{\{3\}}$ on its torus forces $p_3=L$ and $p_1p_2=1$.
Only the identity remains among the integral points.
To treat the three directions on equal terms we allow an arbitrary positive integral identity cube, including one with $\sfA>1$.

\para{Changing the base cube}
On the orbit $T(R)$ of a positive real cube $R$, let $\star_R$ denote normalized multiplication with denominator $f(R)$ in \eqref{eq:law}.
By the character formulas following Lemma~\ref{lem:characters}, this is a group law with identity $R$.
Its coordinates $\lambda_i=p_i/p_i(R)$ multiply subject to $\prod_i\lambda_i=1$.
The entries at $\mn,N$ are fixed.
The entry at $\{i\}$ scales by $\lambda_i^{-1}$ and the entry at $\{i\}^c$ by $\lambda_i$.

For a positive integral base cube $R$ of discriminant $-4d$, set $b_i=b_i(R)$ and $L_i=b_i^2+d$.
For each positive divisor $s$ of $L_i$ write
$\mathfrak j_i(s)=(s,b_i+\sigma)$.
In particular $\mathfrak j_i(p_i)$ is the ideal of the face through $\mn$ in direction $i$.
The computation of \eqref{eq:dirichlet}, now with $\eta=b_i+\sigma$ and $\eta^2=2b_i\eta-L_i$, gives
\begin{equation}\label{eq:dirgeneral}
 \mathfrak j_i(s)\mathfrak j_i(t)=\mathfrak j_i(st)\quad\text{if }st\mid L_i\text{ and }\gcd(s,t,2b_i)=1.
\end{equation}

\begin{lem}\label{lem:rebase}
Let $R,X,Y$ be positive integral projective cubes with $X,Y\in T(R)$.
Then $Z=X\star_R Y$ is integral if and only if
\[ a_B(R)\mid a_B(X)a_B(Y)\qquad(\mn\ne B\subsetneq N). \]
In that case $Z$ is projective and at every vertex $B$ we have
\begin{equation}\label{eq:allideals}
 J_{i,B}(Z)J_{i,B}(R)=J_{i,B}(X)J_{i,B}(Y)\qquad(i\in N).
\end{equation}
In particular $[Z][R]=[X][Y]$.
\end{lem}
\begin{proof}
The six divisibilities give exactly the integrality of the six varying entries.
The discriminant remains $-4d$, so all the functions in $\V$ take integral values by Proposition~\ref{prop:integral}.

Fix $i$ and use $p_i r_i=L_i$ on the whole orbit.
For each prime $\ell$ dividing $\gcd(2b_i,L_i)$ write $\ell^a\parallel L_i$.
Primitivity requires the exponent of $\ell$ in $p_i$ to be zero or $a$.
This holds on $R,X,Y$.
By $p_i(Z)p_i(R)=p_i(X)p_i(Y)$ the exponent on $Z$ is a multiple of $a$ and lies between zero and $a$.
Thus $Z$ is projective.

We can factor $\mathfrak j_i(p_i)$ on each cube into the ideals of the exact prime powers in $p_i$ by \eqref{eq:dirgeneral}.
For $\ell\nmid2b_i$ the contribution of $\ell^j$ is $\mathfrak j_i(\ell)^j$.
For $\ell\mid2b_i$ the only possible contribution besides $\bO$ is $\mathfrak j_i(\ell^a)$.
The equality of the products of the norms therefore matches the ideal factors prime by prime, even if the common product does not divide $L_i$.
This proves \eqref{eq:allideals} for $i\notin B$.
For $i\in B$ each face ideal acquires the factor $(b_i-\sigma)/p_i$, as in Section~\ref{sec:composition}.
The products of these factors on the two sides are equal.
Taking classes gives the last assertion by \eqref{eq:pic}.
\end{proof}

\para{The common divisors}
Now fix the identity cube $E_*$ of Theorem~\ref{thm:reconstruction}.
Write $a=\sfA(E_*)$, $m=z_{\mn}(E_*)$, $e_i=p_i(E_*)$, $t_i=a_{\{i\}}(E_*)$ and $t_i'=a_{\{i\}^c}(E_*)$.
Take $R=E_*$ in the preceding notation and write $g=g(E_*)$.
Equation~\eqref{eq:slices} gives
\[ e_i=t_jt_\ell-a t_i',\qquad r_i(E_*)=t_j't_\ell'-t_i a_N(E_*)\qquad(\{i,j,\ell\}=N). \]
Hence $g$ divides every $e_i$ and $r_i(E_*)$.
Projectivity gives $\gcd(g,2b_i)=1$, while $b_i-b_j=t_jt_j'-t_it_i'$ is divisible by $g$.
For $s>0$ dividing $g$, the ideal $\mathfrak j_i(s)$ is therefore independent of $i$.
Its basis $(s,b_i+\sigma)$ gives precisely the primitive form defining $\chi_*(s)$ in the introduction.
Thus the class is independent of $i$, and \eqref{eq:dirgeneral} gives
\begin{equation}\label{eq:chimul}
 \chi_*(s)\chi_*(t)=\chi_*(st)\qquad(st\mid g).
\end{equation}
If $a=1$, then $g=\gcd(e_1,e_2,e_3,t_1,t_2,t_3)$ and $b_i\equiv-m\pmod g$ by \eqref{eq:z}.
Thus $\chi_*(s)=[F_s]$ with $F_s$ as in Section~\ref{sec:gauss}.

\begin{proof}[Proof of Theorem~\ref{thm:reconstruction}]
For any abelian group $H$ consider the homomorphism
\[ \rho_H:H^3\to H^3,\qquad (x,y,z)\longmapsto(zy^{-1},xz^{-1},yx^{-1}). \]
Its kernel is the diagonal, and its image consists of the triples with product one.
Indeed, $(A,B,(AB)^{-1})$ is the image of $(B,A^{-1},1)$.
By cyclic permutation any two factors suffice.
For $H=G$ this gives \eqref{eq:cyclic}, since Bhargava composition is componentwise by \eqref{eq:pic}.

For $H=\mathbb R_{>0}$ the same map acts on the parameters of $T(E_*)$.
Given $\mathbf s=(s_1,s_2,s_3)\in H^3$, denote by $X_*(\mathbf s)$ the point with face norms
\begin{equation}\label{eq:threefaces}
 \bigl(p_1,p_2,p_3\bigr)=
 \left(e_1\frac{s_3}{s_2},\ e_2\frac{s_1}{s_3},\ e_3\frac{s_2}{s_1}\right).
\end{equation}
Their ratios to $e_1,e_2,e_3$ have product one and determine the point uniquely.
Write $\star=\star_{E_*}$.
For componentwise multiplication of triples we have
\begin{equation}\label{eq:threeproduct}
 X_*(\mathbf s)\star X_*(\mathbf t)=X_*(\mathbf s\mathbf t),
 \qquad X_*(s,s,s)=E_* .
\end{equation}
Varying $s_i$ alone from $(1,1,1)$ gives exactly the locus $p_i=e_i$.
By \eqref{eq:boundaryratios}, applied relative to $E_*$, this is where the second boundary $\F_{\{i\}}$ is fixed at its value on $E_*$.

Write $D_*=D_k(E_*)$.
For both directions of the proof we need the class of $X_*(u_1,u_2,u_3)$ when $u_1,u_2,u_3$ are positive divisors of $g$.
For each cyclic permutation $(i,j,\ell)$ of $(1,2,3)$ set $u=u_\ell$ and $v=u_j$.
Then
\[ p_i=e_i u/v,\qquad a_{\{i\}}=t_i v/u,\qquad a_{\{i\}^c}=t_i' u/v. \]
The entries are integral, and the exponents in $p_i$ at primes dividing $2b_i$ are unchanged.
Thus the point is projective.
Moreover $p_i v=e_i u$ divides $L_i$ since $u\mid r_i(E_*)$.
Applying \eqref{eq:dirgeneral} to both factorizations gives
$\mathfrak j_i(p_i)\mathfrak j_i(v)=\mathfrak j_i(e_i)\mathfrak j_i(u)$.
Here $\mathfrak j_i(e_i)$ is principal.
Consequently
\begin{equation}\label{eq:classaction}
 [X_*(u_1,u_2,u_3)]=\Phi\bigl(\chi_*(u_1),\chi_*(u_2),\chi_*(u_3)\bigr).
\end{equation}

\smallskip
\noindent\emph{Necessity.}
Suppose the families exist.
For fixed $A$ the exact diagonal identity gives $\prod_{j=1}^3 f(Y_j(A))=f(E_*)^3$ for every $f\in\V$.
By the product assertion of Theorem~\ref{thm:localtorus}, each factor lies on $T(E_*)$, even for $k=1$.
We prove this assertion independently in Section~\ref{sec:localtorus}, using Proposition~\ref{prop:rigidity}.
The second boundary then forces $Y_i(A)$ to have the form \eqref{eq:threefaces} with only $s_i$ allowed to differ from one.
This parameter is a positive rational number, being a ratio of integral face norms.
The diagonal identity for $A$ and \eqref{eq:threeproduct} force the three parameters to be equal, since the kernel of $\rho_{\mathbb R_{>0}}$ is the diagonal.
Write their common value as $\tau_A$, so $\tau_1=1$.

Fix $A,B\in G$ and a direction $i$.
By taking $k$ copies from each of the other two families, we can make the ratio $p_i/e_i$ equal to $(\tau_A/\tau_B)^k$ or its reciprocal.
For example, for $i=1$ take $k$ copies of $Y_3(A)$ and $k$ of $Y_2(B)$, then interchange $A$ and $B$.
The ratio for $a_{\{i\}^c}$ equals the face ratio, and the ratio for $a_{\{i\}}$ is its reciprocal.
If $\tau_A/\tau_B$ has reduced denominator $v$, integrality of the two products forces $v^k\mid t_i'$ and $v^k\mid t_i$.
Varying $i$ gives $v\mid D_*$.

Let $n$ be the least positive integer for which every $n_A=n\tau_A$ is integral.
Then $n_1=n$ and $\gcd_{A\in G}n_A=1$ by minimality.
For every $B$ we have $n_B\mid D_*n_A$ for all $A$, whence $n_B\mid D_*$.
We have $Y_1(A)=X_*(n_A,n_1,n_1)$.
Its second form has class $A$, so \eqref{eq:classaction} gives
\begin{equation}\label{eq:translated}
 \chi_*(n_A)=A\chi_*(n_1)\qquad(A\in G).
\end{equation}
Translation by $\chi_*(n_1)$ permutes $G$, proving \eqref{eq:fixedcriterion}.

\smallskip
\noindent\emph{Sufficiency.}
Under \eqref{eq:fixedcriterion} choose positive divisors $n_A$ of $D_*$ with $\chi_*(n_A)=A$ and $n_1=1$.
More generally, any positive divisors of $D_*$ satisfying \eqref{eq:translated} will do.
Define $Y_i(A)$ by \eqref{eq:threefaces} with $s_i=n_A/n_1$ and the other parameters one.
This gives $Y_i(1)=E_*$, the two fixed boundaries and the diagonal identity.

Consider any partial product allowed in the theorem.
Complete each of its three lists to length $k$ with copies of $Y_i(1)$.
If $u_i$ is the product of the $k$ corresponding integers $n_A$ in list $i$, then $u_i\mid D_*^k\mid g$.
By \eqref{eq:threeproduct} the common denominator $n_1^k$ cancels, giving $X_*(u_1,u_2,u_3)$.
The calculation leading to \eqref{eq:classaction} proves integrality and projectivity.
If $A_i$ is the product of the indices in list $i$, then \eqref{eq:chimul} and \eqref{eq:translated} give $\chi_*(u_i)=A_i\chi_*(n_1)^k$.
The common factor cancels in $\Phi$, as required.
The character formulas compute the values of every function in $\V$ in any order of multiplication, and \eqref{eq:local} recovers the cube in any chart.
This also proves that the choices in \eqref{eq:translated} describe all families, uniquely if we impose $\gcd_A n_A=1$.

\smallskip
\noindent\emph{Prescribing the first entry.}
Fix $a,d,k\ge1$.
As in the proof of Theorem~\ref{thm:composition}, choose pairwise coprime positive norms $q_A$ representing $A\in G$, now avoiding the primes dividing $2ad$.
Let $q_1=1$, $P=\prod_A q_A$ and $M=P^h$ with $h$ even and $h\ge k$.
The same lifting argument gives an integer $u$ with
\[ M^3\mid u^2+d,\qquad [(q_A,u-\sigma)]=A\quad(A\in G). \]
Indeed we start with $u\equiv-b_A\pmod{q_A}$ for the ideals $(q_A,b_A+\sigma)$ of Lemma~\ref{lem:avoid} and lift to the powers $q_A^{3h}$.
As $\gcd(M,2u)=1$, repeated application of \eqref{eq:dirichlet} with $m=u$ shows that $(M,u-\sigma)$ has class $(\prod_A A)^h=1$, since inversion permutes $G$.
Choose a generator $\alpha$ of its conjugate $(M,u+\sigma)$.
It has norm $M$ and $(\alpha)^3=(M^3,u+\sigma)$ by \eqref{eq:dirichlet} applied to the conjugate ideal.

Choose a positive integer $m\equiv au\pmod{M^3}$ with $m\equiv1\pmod a$, possible since $\gcd(M,a)=1$.
Then $\mu=m+a\sigma$ lies in $(\alpha)^3$.
In the three copies of $\bO$ take the first basis vectors
\[ \alpha_1=\alpha_2=\alpha,\qquad \alpha_3=\mu/\alpha^2. \]
All three lie in $(\alpha)$ and are primitive vectors of the lattice $\bO$.
Indeed a rational prime dividing any one of them in $\bO$ would divide both coefficients of $\mu$.
Complete each to a positively oriented basis $(\alpha_i,\beta_i)$.
By \eqref{eq:products} and \eqref{eq:pairing} the resulting cube represents the identity, has $w_{\mn}=\mu$, and has $e_1=e_2=M$ and $M\mid e_3$.

Replacing $\beta_i$ by $\beta_i+n\alpha_i$ adds $na$ to $t_i$ and $ne_i$ to $b_i$, independently in the three directions.
Thus we can arrange $M\mid t_i$ and make all $b_i$ arbitrarily large.
The identity $a t_i'=t_jt_\ell-e_i$ then gives $M\mid t_i'$.
For positivity use \eqref{eq:transfer} to write
\[ w_B=\mu\prod_{i\in B}\frac{b_i+\sigma}{e_i}. \]
As in \eqref{eq:pos}, we choose the $b_i$ so that $\arg\mu+\sum_i\arg(b_i+\sigma)<\pi/2$.
All $w_B$ are then in the first quadrant, and $h_{ij}>0$.
Thus $E_*$ is positive integral with $M\mid g(E_*)\mid e_1=M$.
Finally $a b_i=e_i t_i-m\equiv-au\pmod M$, so $\mathfrak j_i(q_A)=(q_A,u-\sigma)$.
As $q_A^k\mid M$, each $A$ occurs in \eqref{eq:fixedcriterion}.
\end{proof}

\para{Multiplying arbitrary cube classes}
For $g=(A,B,(AB)^{-1})$ take the representative $Z_g=Y_1(B)\star Y_2(A^{-1})$.
If $g'=(A',B',(A'B')^{-1})$, the case $k=2$ gives
\[ Z_g\star Z_{g'}=\bigl(Y_1(B)\star Y_1(B')\bigr)\star\bigl(Y_2(A^{-1})\star Y_2(A'^{-1})\bigr). \]
The two inner products compute Gauss composition on their respective families.
The outer product has class $\Phi(BB',(AA')^{-1},1)=gg'$.
Changing a lift through $\Phi$ multiplies its three components by a common class, which cancels in the product under $\Phi$.

We can also prescribe a lower bound on the number of representatives of every class in a single orbit.

\begin{cor}\label{cor:many}
Fix positive integers $a,d,s,k$.
There is a positive integral identity cube $E_*$ with $\sfA(E_*)=a$ and discriminant $-4d$ such that each class in $\Cd$ has at least $s^2$ distinct positive integral representatives on $T(E_*)$.
We can choose them so that every nonempty normalized product of at most $k$ factors, with repetitions allowed, is positive integral and projective and represents the product class.
\end{cor}
\begin{proof}
In the construction of Theorem~\ref{thm:reconstruction} choose $Q=t^2+d>1$ prime to $2ad\prod_A q_A$.
For this, take $t$ congruent to one at primes dividing $d$ and zero at the other primes to be avoided.
Then $(Q,t-\sigma)=(t-\sigma)$ is principal.
Replace $P$ by $Q^s\prod_A q_A$ and impose $u\equiv t\pmod Q$ before lifting.
The same construction gives $g(E_*)=P^h$ with $h\ge k$, $\chi_*(Q)=1$ and $\chi_*(q_A)=A$.

For the class $(A,B,(AB)^{-1})$ take
\[ X_*(q_B Q^i,q_{A^{-1}} Q^j,1)\qquad(1\le i,j\le s). \]
The third parameter is one, so the first two face norms in \eqref{eq:threefaces} distinguish all $s^2$ points.
In any product of at most $k$ of the chosen points, each parameter divides $P^k$ and hence $g(E_*)$.
Equations \eqref{eq:threeproduct}, \eqref{eq:classaction} and \eqref{eq:chimul} give the assertions.
\end{proof}

\para{The face exchange on the three families}
Fix $i$ and let $j,\ell$ be the other two directions.
For a projective integral point of $T(E_*)$ with $p_i=e_i$, the two remaining face ideals satisfy
\[ \mathfrak j_j(p_j)\mathfrak j_\ell(p_\ell)=(m-a\sigma)\mathfrak j_i(e_i)^{-1},\qquad p_jp_\ell=(m^2+da^2)/e_i . \]
This is \eqref{eq:idealflip} at $\mn$.
At $\{i\}$ both $\bar w_{\mn}$ and the factor $J_{i,\mn}$ in \eqref{eq:idealvertex} acquire the multiplier $(b_i-\sigma)/e_i$, so the same exchange holds there.
Since $\mathfrak j_i(e_i)$ is principal, the exchange pairs inverse classes.
Lemma~\ref{lem:rebase} shows that projection to either remaining form respects Gauss composition whenever the normalized product is integral, even beyond the chosen representatives.

On this family we can compute the product in a chart of either corner structure with its own boundary fixed.
Mixed products preserve $\F_{\mn}$ and its reversal $\F_N$, while the three boundaries $\F_{\{i\}}$ may vary.
In a transported chart we must apply normalized multiplication to the frozen coordinates as well, using the signed values as in Section~\ref{sec:gauss}.

\begin{example}[A composition torus with 19 integral points]\label{ex:hexagon}
Take $d=5$ and the same oriented basis $(\sigma-2,2\sigma-5)$ in each of the three copies of $\bO$.
The determinant is one, so the cube $E_*$ represents the identity.
For $|B|=0,1,2,3$, the products in \eqref{eq:products} give the successive entries $7,18,45,110$ and half-traces $22,45,90,175$.
In each direction $(p_i,b_i,r_i)=(9,20,45)$, so $g(E_*)=9$ and $(\sfA,\sfZ,d)=(7,175,5)$.
By Example~\ref{ex:compose} the Gauss group has just one nonidentity class $A$.
We have $\chi_*(3)=A$, since $(3,20+\sigma)$ has index three and $x^2+5y^2$ does not represent three.
Now $D_2=3$ and $D_3=1$, so $k=2$ is sharp.
The two choices for $\tau_A$ are $3$ and $1/3$.
Taking $\tau_A=3$ gives the three norm triples
\[ (9,27,3),\qquad (3,9,27),\qquad (27,3,9). \]
Here $X=Y_1(A)$ has $a_{\{3\}}(X)=3\cdot18=54$, and the other two cubes are its cyclic permutations.
The first two give a product with norms $(3,27,9)$. Multiplying by the third returns $E_*$.

We now determine all the integral points on this orbit.
For a point with parameters $\lambda_i=p_i/9$ the six varying entries are $18/\lambda_i$ and $45\lambda_i$.
Thus the reduced numerator of each $\lambda_i$ divides $18$ and its denominator divides $45$.
Since $\prod_i\lambda_i=1$, only the common prime $3$ can occur.
The integral points are precisely
\[ \lambda_i=3^{h_i},\qquad -2\le h_i\le2,\quad h_i\in\Z,\qquad h_1+h_2+h_3=0. \]
All are projective, since $p_i=3^{2+h_i}$ and $r_i=5\cdot3^{2-h_i}$ with $b_i=20$.
By \eqref{eq:dirgeneral} the class in direction $i$ is $A^{h_i}$.
Figure~\ref{fig:hexagon} shows the resulting distribution.

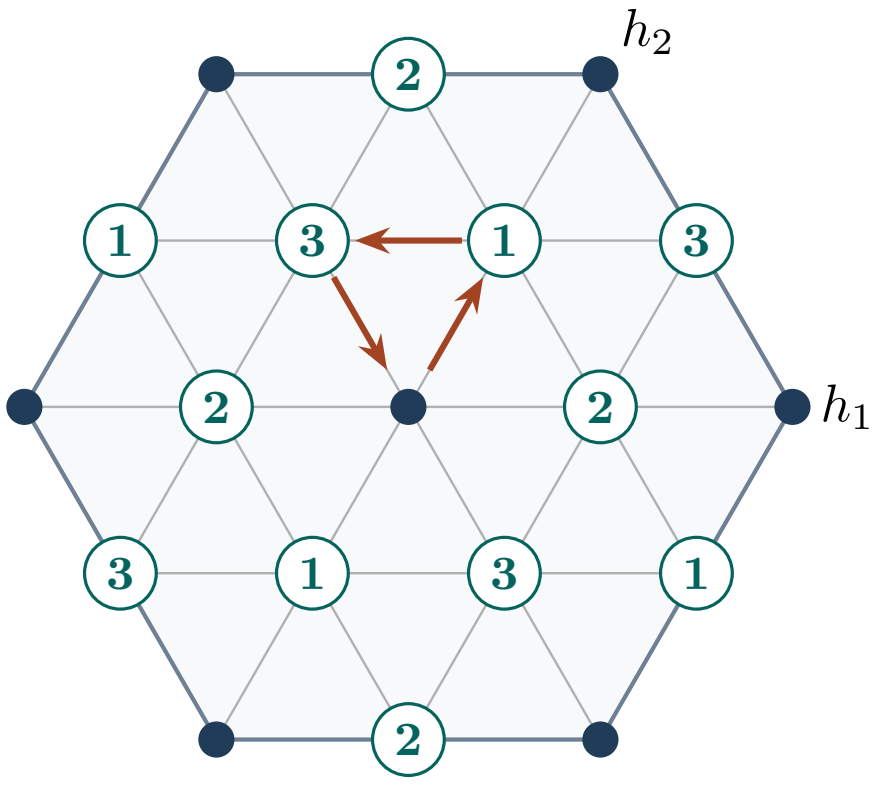
\begin{figure}[htbp]
\centering
\begin{minipage}[c]{.46\linewidth}
\centering
\begin{tikzpicture}[x={(1.27cm,0cm)},y={(.635cm,1.10cm)},font=\small]
\fill[navy!3] (2,0)--(0,2)--(-2,2)--(-2,0)--(0,-2)--(2,-2)--cycle;
\foreach \x in {-2,...,2}{
 \pgfmathtruncatemacro{\lo}{max(-2,-2-\x)}
 \pgfmathtruncatemacro{\hi}{min(2,2-\x)}
 \draw[black!31,line width=.45pt] (\x,\lo)--(\x,\hi) (\lo,\x)--(\hi,\x);
 \draw[black!31,line width=.45pt] (\lo,{-\x-\lo})--(\hi,{-\x-\hi});
}
\draw[navy!65,thick] (2,0)--(0,2)--(-2,2)--(-2,0)--(0,-2)--(2,-2)--cycle;
\foreach \x in {-2,...,2}{
 \foreach \y in {-2,...,2}{
  \pgfmathtruncatemacro{\ok}{abs(\x+\y)}
  \ifnum\ok<3
   \pgfmathtruncatemacro{\idx}{mod(abs(\x),2)*2+mod(abs(\y),2)}
   \ifcase\idx
    \fill[navy] (\x,\y) circle (3.4pt);
   \else
    \node[circle,inner sep=0pt,minimum size=13.5pt,draw=pine,line width=.6pt,fill=white,text=pine,font=\footnotesize\bfseries] at (\x,\y) {\idx};
   \fi
  \fi
 }
}
\foreach \x/\y/\u/\v in {0/0/0/1,0/1/-1/1,-1/1/0/0}
 \draw[-{Stealth[length=2.3mm]},line width=1.15pt,clay,shorten <=8pt,shorten >=8pt] (\x,\y)--(\u,\v);
\node[right] at (2.04,0) {$h_1$};
\node[above right] at (0,2) {$h_2$};
\end{tikzpicture}
\end{minipage}\hfill
\begin{minipage}[c]{.51\linewidth}
\centering
\begin{tabular}{@{}ccc@{}}
\toprule
Symbol & Form classes & Points\\ \midrule
{\color{navy}$\bullet$} & $(1,1,1)$ & 7\\
{\color{pine}\textbf{1}} & $(1,A,A)$ & 4\\
{\color{pine}\textbf{2}} & $(A,1,A)$ & 4\\
{\color{pine}\textbf{3}} & $(A,A,1)$ & 4\\
\bottomrule
\end{tabular}

\medskip
\raggedright
Starting at the centre, follow the arrows to add the exponent triples of $Y_1(A)$, $Y_2(A)$ and $Y_3(A)$ in order. Their sum is zero.
\end{minipage}
\caption{The integral points of $T(E_*)$ at discriminant $-20$, in coordinates $(h_1,h_2)$ with $h_3=-h_1-h_2$. A number marks the unique even coordinate of a triple with two odd coordinates.}\label{fig:hexagon}
\end{figure}

Every point occurs as a mixed product with at most two factors per family.
Indeed $\ell_i$ copies of $Y_i(A)$ give the exponent triple $(\ell_3-\ell_2,\ell_1-\ell_3,\ell_2-\ell_1)$.
Given $h=(h_1,h_2,h_3)$, start with $(\ell_1,\ell_2,\ell_3)=(h_2,-h_1,0)$ and subtract the smallest entry from all three.
The largest difference is $\max_i|h_i|\le2$.

Finally replace $\beta_1$ by $\beta_1+\alpha_1$.
The new cube still represents the identity and has the same $m$ and $p_i$.
But $t_1$ rises to $25$ and $\sfZ$ to $265$, so the new identity cube has $g=1$.
At this identity even the bound $k=1$ is impossible.
\end{example}

\para{Why the diagonal equality matters}
Equality of classes in part (iii) of Theorem~\ref{thm:reconstruction} would follow from (ii) alone.
For instance, take $d=5$, $m=101$, $L=3^6\cdot14$ and \eqref{eq:common}.
The identity $E_*=X(1,9)$ has norms $(1,9,1134)$ and $g=1$.
Write $A$ for the nonprincipal class $[F_3]$.
For $Y_i(A)$ use the respective parameters $3,1/3,3$ in \eqref{eq:threefaces}.
With $\ell_i$ copies from family $i$, $0\le\ell_i\le2$, the norms are
\[ (3^{\ell_2+\ell_3},\ 3^{2+\ell_1-\ell_3},\ 14\cdot3^{4-\ell_1-\ell_2}). \]
These points are integral by \eqref{eq:common} and projective by \eqref{eq:primitive}.
By \eqref{eq:gausslaw} the first two classes are the corresponding powers of $A$, giving (i) and (ii) since $A^2=1$.
The diagonal product has norms $(9,9,126)$, so its class is trivial but it differs from $E_*$.

\section{Marked paths and the cluster complex}\label{sec:paths}
We construct a simplicial complex on the 26 functions in $\V\setminus\F$.
In Section~\ref{sec:lp} we prove that its maximal faces are precisely the clusters of the LP algebra.
A \emph{facet} of a simplicial complex is a maximal face.
A \emph{ridge} is a face of codimension one in a facet.
The \emph{link} of a face $F$ consists of the faces disjoint from $F$ whose union with $F$ is a face.

\subsection{Reading a path}
Take a shortest path from $\mn$ to $N$ along the edges of the cube.
Each step adds one direction to the current subset.
Mark a vertex, one step, or two consecutive steps.
In the last case the mark is the whole square spanned by those steps, and we distinguish the two routes across it.
The diagonal between the start and end of the mark is a long side of the diagonal rectangle determined by the two marked directions (Figure~\ref{fig:coordinates}).
Choose a cube edge $e$ that meets the mark in exactly one vertex.
For a square the intersection may be the corner missed by the path.

The two faces containing $e$ give the face norms. The three steps of the path supply the remaining variables as follows.
\begin{center}
\begin{tabular}{@{}ll@{}}
\toprule
Step & Variable\\ \midrule
Before the mark, arriving at $B$ & $a_B$\\
First marked step, in direction $i$ & $b_i$\\
Second marked step, in direction $j$ & $h_{ij}$\\
After the mark, leaving $B$ & $z_B$\\
\bottomrule
\end{tabular}
\end{center}
For instance, a mark at the vertex $B$ gives both $a_B$ and $z_B$ once we include the frozen variables at the two ends.
Let $\T$ be the family of five-element sets obtained in this way.
We denote by $\Delta$ the simplicial complex whose faces are the subsets of members of $\T$.

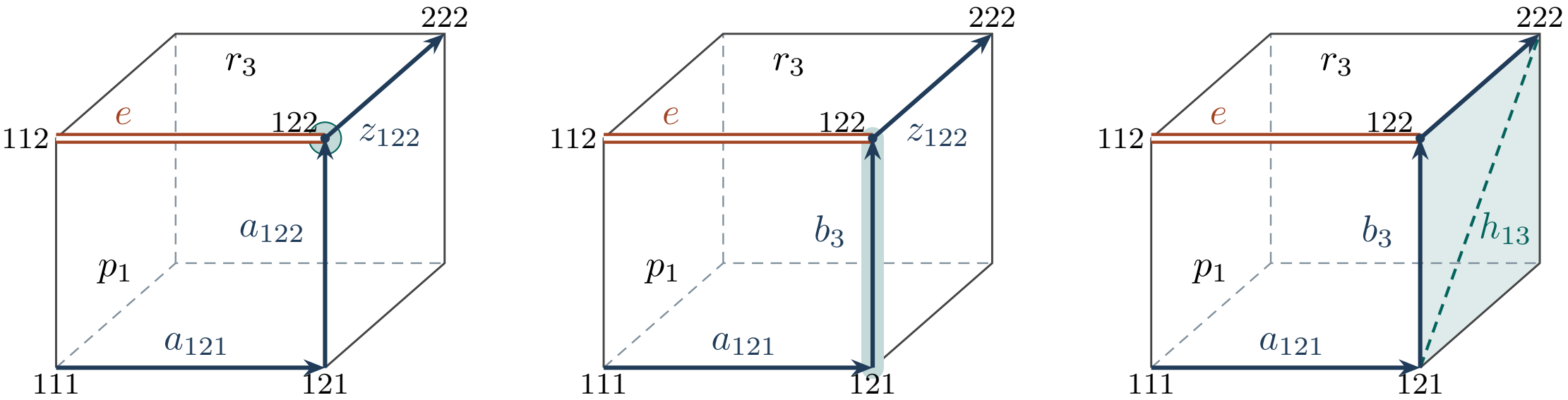
\begin{figure}[htbp]
\centering
\begin{tikzpicture}[x=1cm,y=1cm,
 cubeedge/.style={line width=.55pt,draw=black!73},
 route/.style={draw=navy,line width=1.15pt,-{Stealth[length=2mm,width=1.55mm]}},
 ghost/.style={draw=fog,densely dashed,line width=.45pt},
 vertex/.style={font=\scriptsize,inner sep=1.6pt}, lab/.style={font=\small,inner sep=1pt}]
\foreach \m/\xx in {1/0,2/5.13,3/10.26}{
\begin{scope}[shift={(\xx,0)}]
 \cubevertices
 \ifnum\m=3
   \fill[pine!13] (u)--(s)--(f)--(v)--cycle;
   \draw[pine,densely dashed,thick] (u)--(f);
 \fi
 \draw[ghost] (o)--(h)--(s) (h)--(t);
 \draw[cubeedge] (o)--(w)--(t)--(f)--(s)--(u);
 \ifnum\m=1 \filldraw[fill=pine!24,draw=pine,thin] (v) circle (4.3pt);\fi
 \ifnum\m=2 \draw[pine!24,line width=6pt,line cap=round] (u)--(v);\fi
 \draw[clay,double=white,double distance=1.25pt,line width=.82pt] (w)--(v);
 \draw[route] (o)--(u);
 \draw[route] (u)--(v);
 \draw[route] (v)--(f);
 \fill[navy] (v) circle (1.25pt);
 \node[vertex,below] at (o) {$111$};
 \node[vertex,below] at (u) {$121$};
 \node[vertex,left] at (w) {$112$};
 \node[vertex,above left] at (v) {$122$};
 \node[vertex,above] at (f) {$222$};
 \node[lab,clay] at (.63,2.36) {$e$};
 \node[lab] at (.56,.9) {$p_1$};
 \node[lab] at (1.74,2.84) {$r_3$};
 \node[lab,navy] at (1.32,.22) {$a_{121}$};
 \ifnum\m=1
  \node[lab,navy,left] at (2.38,1.28) {$a_{122}$};
 \else
  \node[lab,navy,left] at (2.32,1.28) {$b_3$};
 \fi
 \ifnum\m=3
  \node[lab,pine] at (3.32,1.31) {$h_{13}$};
 \else
  \node[lab,navy] at (3.13,2.18) {$z_{122}$};
 \fi
\end{scope}}
\end{tikzpicture}
\caption{Enlarging the mark along the same path. The double line is the edge $e$ and meets each mark at $122$. The changes are $a_{122}\ex b_3$ and then $z_{122}\ex h_{13}$. The dashed diagonal in the last square joins $121$ to $222$.}\label{fig:paths}
\end{figure}

\begin{prop}\label{prop:count}
The marked paths with an edge $e$ are in bijection with $\T$. In particular, $\Delta$ has 192 facets.
\end{prop}
\begin{proof}
From the two face norms we recover $e$ as the intersection of their faces.
Adjoin $\sfA$ and $\sfZ$ to the five variables.
The indices of the $a$'s in increasing order of inclusion give the path up to the start of the mark.
The indices of the $z$'s in increasing order give the path from the end of the mark to $N$.
The difference between the two ends of the mark has size zero, one or two.
Only in the last case is a step order still needed, and $b_i$ specifies the first marked direction.

At a marked vertex there are three incident edges.
For a marked step we can leave either end in either transverse direction.
For a marked square we can take the perpendicular edge at any of its four vertices.
The count in the introduction follows.
\end{proof}

\subsection{Three chains}
Write $A,M,Z$ for the sets of directions before, in and after the mark, respectively.
They partition $N$.
Read the first part forwards, the marked part forwards and the last part \emph{backwards}.
For nonempty subsets $I$ write
\[ \Alab_I=a_I,\qquad \Blab_I=c_I\quad(1\le |I|\le2),\qquad \Zlab_I=z_{I^c}. \]
The variables from each list are indexed by its nonempty initial segments.
For instance, the order $i,j$ in the middle gives $\Blab_{\{i\}}=b_i$ and $\Blab_{ij}=h_{ij}$.
Thus a facet has three chains of subsets, with respective largest sets $A,M,Z$.
An empty list contributes no variables.

The edge $e$ is parallel to one direction, say $k$, and its two face norms specify the two other coordinates.
For each direction the possible lists are as follows.
\begin{equation}\label{eq:choices}
\begin{array}{c|ccc}
 \text{information from } e & r_i\text{ present} &p_i\text{ present}& i=k\\ \hline
 \text{possible lists for }i & A,M&M,Z&A,Z .
\end{array}
\end{equation}
Indeed, an unmarked direction is fixed throughout the mark at $2$ if it comes before the mark and at $1$ otherwise.
The direction of $e$ cannot be marked, since then $e$ would meet the mark in the entire edge or miss it.
Conversely, these conditions ensure precisely one point of intersection.

\begin{prop}\label{prop:sphere}
The complex $\Delta$ is obtained from the boundary of a $5$-simplex by stellar subdivisions.
In particular it is the boundary complex of a simplicial $5$-polytope.
\end{prop}
\begin{proof}
Partition the six vertices of the simplex into three pairs.
This writes the simplex as the \emph{join} of three segments, meaning that a face is a union of faces, possibly empty, from the three segments.
Subdivide the $i$th segment into four edges in the order
\begin{equation}\label{eq:segments}
 \Alab_{\{i\}}\ \text{---}\ r_i\ \text{---}\ \Blab_{\{i\}}\
 \text{---}\ p_i\ \text{---}\ \Zlab_{\{i\}} .
\end{equation}
The facets on the boundary of the join consist of an endpoint in one segment and one small edge in each of the other two.
The endpoint specifies the direction of $e$.
The two small edges record the face norms and the corresponding choices of lists in \eqref{eq:choices}.
This describes the three sets $A,M,Z$ without any order on them.

For each of the three families $\Alab,\Blab,\Zlab$, subdivide the faces spanned by its vertices with singleton indices, in decreasing order of dimension, down to edges.
In a \emph{stellar subdivision} at a face we insert a vertex in its relative interior and replace the face by the cone over its boundary, keeping its link.
Index the new vertex by the corresponding subset of directions in that family.
No face contains three vertices of the family $\Blab$, since one segment contributes an endpoint.

On each boundary facet these operations take the barycentric subdivision of each of the three simplices on the lists and then their join with the two face norms.
This follows because subdivision of a face in one factor of a join commutes with taking the join.
The maximal flags in a subdivided simplex are precisely the orders of its vertices.
We obtain exactly the three chains above.

The initial edge subdivisions are also stellar.
In each segment we insert $\Blab_{\{i\}}$ first and then $r_i,p_i$.
To realize each step polytopally, take a point in the relative interior of the face and move it a sufficiently small distance outwards on the ray from an interior point of the polytope.
The visible facets are precisely the ones containing the face.
Taking the convex hull with this new point realizes the stated subdivision.
\end{proof}

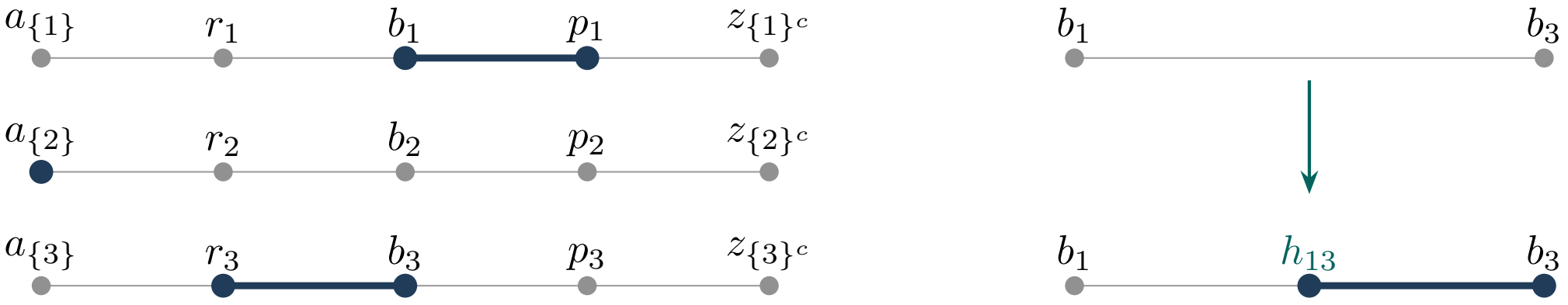
\begin{figure}[htbp]
\centering
\begin{tikzpicture}[x=1cm,y=1cm,
   dot/.style={circle,inner sep=0pt,minimum size=4.6pt,fill=black!43},
   chosen/.style={circle,inner sep=0pt,minimum size=5.8pt,fill=navy},
   textlabel/.style={font=\small,above,inner sep=3.6pt}]
 \foreach \i/\y in {1/1.94,2/.97,3/0}{
  \draw[black!38] (0,\y)--(6.2,\y);
  \foreach \x in {0,1.55,3.1,4.65,6.2}{\node[dot] at (\x,\y) {};}
  \node[textlabel] at (0,\y) {$a_{\{\i\}}$};
  \node[textlabel] at (1.55,\y) {$r_{\i}$};
  \node[textlabel] at (3.1,\y) {$b_{\i}$};
  \node[textlabel] at (4.65,\y) {$p_{\i}$};
  \node[textlabel] at (6.2,\y) {$z_{\{\i\}^c}$};
 }
 \draw[navy,line width=1.7pt] (3.1,1.94)--(4.65,1.94) (1.55,0)--(3.1,0);
 \foreach \x/\y in {3.1/1.94,4.65/1.94,0/.97,1.55/0,3.1/0}{\node[chosen] at (\x,\y) {};}
 \draw[black!38] (8.8,1.94)--(12.8,1.94);
 \draw[black!38] (8.8,0)--(12.8,0);
 \draw[navy,line width=1.7pt] (10.8,0)--(12.8,0);
 \foreach \y in {0,1.94}{
   \node[dot] at (8.8,\y) {};
   \node[dot] at (12.8,\y) {};
   \node[textlabel] at (8.8,\y) {$b_1$};
   \node[textlabel] at (12.8,\y) {$b_3$};
 }
 \node[chosen] at (10.8,0) {};
 \node[chosen] at (12.8,0) {};
 \node[textlabel,pine] at (10.8,0) {$h_{13}$};
 \draw[thick,pine,-{Stealth[length=2mm]}] (10.8,1.75)--(10.8,.78);
\end{tikzpicture}
\caption{Recovering $C_0$ from the join. On the left we choose two small edges and the vertex $a_{\{2\}}$. On the right the edge joining the vertices $b_1$ and $b_3$ is subdivided at $h_{13}$. The marked order $3,1$ selects the half containing $b_3$.}\label{fig:join}
\end{figure}

For $C_0$, the direction of the auxiliary edge is $2$.
The small edges in directions $1$ and $3$ contribute $\{b_1,p_1\}$ and $\{r_3,b_3\}$.
The vertex in direction $2$ contributes $a_{\{2\}}$.
Subdividing the edge $\{b_1,b_3\}$ introduces $h_{13}$ and gives the two possible orders of the marked steps (Figure~\ref{fig:join}).

\subsection{Flips}
Two distinct facets are \emph{adjacent} if they share four vertices.
By Proposition~\ref{prop:sphere} the adjacency graph is connected and every ridge belongs to exactly two facets.
For $C\in\T$ and $x\in C$, let $C_x$ denote the other facet containing $C\setminus\{x\}$, and let $x^\star$ be the element of $C_x\setminus C$.

We call the passage from $C$ to $C_x$ a \emph{flip}.
There are three \emph{internal flips}, which keep $e$ fixed.
For a variable in a chain, find the direction added to obtain its index.
If it is not last in its list, interchange it with the next direction.
If it is last, move it to the end of the other list allowed by \eqref{eq:choices}.
Read the last list backwards again to reconstruct the path.
In either case only the chosen variable changes.

There are two \emph{boundary flips}, which keep the marked path fixed.
In the face of the norm being kept, take the unique other edge meeting the mark in one vertex.
Indeed, that face meets the mark in a vertex or a segment.
The two admissible edges meet at this vertex in the first case and leave opposite ends of the segment in the second.
The other face containing the new edge gives $x^\star$.

\begin{example}\label{ex:flips}
For $C_0$ in Section~\ref{sec:seedexample}, shown in the last panel of Figure~\ref{fig:paths}, the lists are $(2)$, $(3,1)$ and the empty list.
Moving $2$ to the last list exchanges $a_{121}$ with $z_{212}$.
Interchanging $3,1$ exchanges $b_3$ with $b_1$ while preserving $h_{13}$.
Moving $1$ to the last list gives the middle panel.
Sliding $e$ across the face of $r_3$ replaces $p_1$ by $r_1$, and sliding it across the face of $p_1$ replaces $r_3$ by $p_3$.
These are the five changes in \eqref{eq:example}.
\end{example}

\subsection{Minimal nonfaces}\label{sec:nonfaces}
We represent each set of variables by its squarefree product.
A \emph{norm in direction $i$} means a choice of $p_i$ or $r_i$.

\begin{lem}\label{lem:nonfaces}
The following squarefree products correspond to the minimal nonfaces of $\Delta$.
\begin{enumerate}
\item The product of two variables in the same family $\Alab,\Blab,\Zlab$ with incomparable indexing sets, or in different families with intersecting indexing sets.
\item $p_i r_i$, $\Alab_I p_i$ for $i\in I$, and $\Zlab_I r_i$ for $i\in I$.
\item $c_M n_{M^c}(B)$ for $M\subsetneq N$ and $B\subseteq M^c$, with $c_{\mn}=1$.
\end{enumerate}
There are 157 pairs and 20 triples.
\end{lem}
\begin{proof}
Within each family the prescribed subsets must form a chain.
Its largest set specifies all the singleton vertices needed before subdivision.
The three largest sets must be disjoint.
Together with the norms, these singleton vertices must give a face on each segment \eqref{eq:segments}.
This is precisely what the first two conditions enforce.

Such a face of the join lies on its boundary if and only if in some direction it uses either no vertex or just an endpoint.
Equivalently, there is a direction with neither a norm nor membership in the largest middle set $M$.
The obstruction is a norm in each direction of $M^c$, together with $c_M$ if $M\ne\mn$.
This gives the third condition, and removing any one factor removes the obstruction.
All the forbidden pairs are minimal since every variable occurs in some facet.

For the count, the three families give $9+9+9$ incomparable pairs.
The intersections across families give $37$ pairs between $\Alab$ and $\Zlab$ and $30$ for each of the other two pairs of families.
Part (ii) gives $3+12+12$ pairs.
Part (iii) adds six pairs, eight triples of norms and twelve triples with one $b_i$.
\end{proof}

Thus $\Delta$ is \emph{nonflag}, meaning that pairwise compatibility does not suffice for a set to be a face.
For instance $p_1,p_2,p_3$ occur pairwise but never all together.
Such a failure of the flag property is known for LP algebras \cite[Remark~3.8]{LP}.
In ordinary cluster algebras of finite type, faces are characterized by pairwise compatibility \cite[Theorem~1.13 and Section~3]{FZ}.

The face numbers of $\Delta$ in dimensions zero through four are $(26,168,432,480,192)$.
Indeed, there are $\binom{26}{2}-157$ edges and $5\cdot192/2$ ridges.
The remaining count follows from the Euler characteristic of the $4$-sphere.

\section{Straightening products of cube functions}\label{sec:straight}
In this section a monomial in $\V$ is standard if its mutable factors belong to a common facet of $\Delta$.
We prove that these monomials form a $\Z$-basis of $\RZ$.
We use \emph{straightening} to mean replacing a product supported on a minimal nonface by a sum of products of smaller weight.
All coefficients in the replacements will be nonnegative integers.

\subsection{The relations}
We use Lemma~\ref{lem:products} to straighten the minimal nonfaces of Section~\ref{sec:nonfaces}.
For entries or half-traces indexed by $B,C$, write
\[ A=B\cap C,\qquad U=B\setminus C,\qquad V=C\setminus B,\qquad L=B\cup C,\qquad J=N\setminus(U\cup V). \]
With this notation we have
\begin{equation}\label{eq:sort}
 \begin{aligned}
 a_B a_C &=a_A a_L+n_J(A)s_U s_V,\\
 z_B z_C &=z_A z_L+d\,n_J(A)s_U s_V,\\
 a_B z_C &=a_A z_L+n_J(A)s_U c_V.
 \end{aligned}
\end{equation}
Use the first two identities for incomparable $B,C$ and the last when $B\not\subseteq C$.
To prove the first two, compare the coefficients of $1$ in \eqref{eq:tensor} for $(B,C)$ and $(A,L)$.
The two differences $z_Bz_C-z_Az_L$ and $d(a_Ba_C-a_Aa_L)$ are equal, and their sum is $2d\,n_J(A)s_U s_V$.
For the last identity, take the coefficient of $\sigma$ in $w_Bw_C=w_Aw_L$ and in $\bar w_C w_B=n_J(A)g_U\bar g_V$.
Adding the resulting equations and using the same formula for $\bar w_Aw_L$ gives the claim.

To straighten a product of an entry or half-trace with $c_M$, let $M=U\sqcup V$ with $1\le |M|\le 2$ and take $A\subseteq M^c$. Then
\begin{equation}\label{eq:middle}
 \begin{aligned}
 a_{AU} c_M&=r_U c_V a_A+s_U p_V z_{AM} &&(U\ne\mn),\\
 z_{AU} c_M&=d\,r_U s_V a_A+c_U p_V z_{AM} &&(V\ne\mn).
 \end{aligned}
\end{equation}
Indeed, \eqref{eq:transfer} gives $p_V z_{AM}=c_V z_{AU}-d s_V a_{AU}$ and $r_U a_A=c_U a_{AU}-s_U z_{AU}$.
Substitution on the right of \eqref{eq:middle} leaves the factor $c_U c_V-d s_U s_V=c_M$.
For example, setting $U=\{i\}$ and $V=\{j\}$ in the second equation gives $z_{Ai}h_{ij}=d r_i a_A+b_i p_j z_{Aij}$.
This is the third exchange of \eqref{eq:example} for $A=\{2\}$, $i=3$, $j=1$.

For $c_U c_V$ with incomparable indices the three possibilities, up to a permutation of $i,j,k$, are
\begin{equation}\label{eq:ridge}
 b_i b_j=h_{ij}+d,\qquad
 b_i h_{jk}=c_N+d(b_j+b_k),\qquad
 h_{ij}h_{ik}=b_i c_N+d(b_i^2+d).
\end{equation}
These follow by expanding \eqref{eq:cs}.
In all relations we expand $c_N$ and $s_M$ by \eqref{eq:coords}.
In particular, the use of $c_N$ introduces no new variable.

The remaining products involve face norms. For $i\notin B$ use
\begin{equation}\label{eq:face}
 p_i r_i=b_i^2+d,\quad p_i a_{Bi}=b_i a_B+z_B,\quad r_i z_B=b_i z_{Bi}+d a_{Bi}.
\end{equation}
The last two follow from \eqref{eq:transfer}.
For part (iii) of Lemma~\ref{lem:nonfaces} use \eqref{eq:polar}.
The twenty cubic relations have a direct interpretation on the cube.
At each vertex $B$ the product of the three incident face norms straightens to $z_B^2+d a_B^2$.
Along each edge from $B$ to $Bi$ with $i\notin B$, the product of the two incident face norms times $b_i$ straightens to $z_Bz_{Bi}+d a_Ba_{Bi}$.
This completes the list.

\subsection{A decreasing weight}
Let $f$ be the function on $\{0,1,2,3\}$ with successive values $0,8,11,13$.
We give $d$ weight zero and each face norm weight $9$.
For the remaining indeterminates we set
\begin{equation}\label{eq:weight}
 \wt(a_B)=\wt(z_{B^c})=f(|B|),\qquad \wt(b_i)=8,\qquad \wt(h_{ij})=15 .
\end{equation}
Weights add under multiplication of monomials.
The weight of a nonzero polynomial is the maximum of the weights of its monomials.

\begin{lem}\label{lem:decrease}
In each straightening relation every summand on the right has weight strictly smaller than the left side.
\end{lem}
\begin{proof}
Write $u=|U|$, $v=|V|$ and $a=|A|$.
In \eqref{eq:sort} the first summand has smaller weight by strict concavity of $f$ for two variables of the same family and by strict increase of $f$ for $a_Bz_C$.
By \eqref{eq:coords} and \eqref{eq:weight}, $\wt(s_M)$ takes the successive values $0,8,15$ for $|M|=1,2,3$.
The same values occur for $\wt(c_M)$ when $|M|=0,1,2$.
In the first two equations $u,v\ge1$, so the second summand has weight at most $9$, whereas the left side has weight at least $16$.

In the mixed product $a_Bz_C$ we have $u\ge1$ and $u+v\le3$.
Since $\wt(s_U)\le8(u-1)$ and $\wt(c_V)\le8v$, we obtain
\[ \wt(n_J(A)s_U c_V)\le 9(3-u-v)+8(u-1)+8v=19-u-v\le18. \]
The weight of $a_Bz_C$ is $f(a+u)+f(3-a-v)$.
Both arguments are positive, so the weight is at least $8+11=19$ unless both arguments equal one.
Then $a=0$, $u=1$ and $v=2$, so the second summand has weight $15<16$.

For the first equation of \eqref{eq:middle}, compare $f(a+u)+\wt(c_M)$ with
\[ 9u+\wt(c_V)+f(a),\qquad \wt(s_U)+9v+f(3-a-u-v). \]
By concavity of $f$, the difference from the first expression is smallest at $a=3-u-v$.
The difference from the second is smallest at $a=0$ by monotonicity.
For $(u,v)=(1,0),(1,1),(2,0)$ the smaller of these two differences is $1,1,2$, respectively.
The second equation interchanges $u,v$ and replaces $a$ by $3-a-u-v$.

The left sides in \eqref{eq:ridge} have weights $16,23,30$, with maxima $15,13,21$ on the right.
The three inequalities in \eqref{eq:face} follow from $9>8$ and the values of $f$.
Finally, for $|M|=0,1,2$ the left side of \eqref{eq:polar} has weight $27,26,24$, respectively, and the maximum on the right is $26,24,21$.
\end{proof}

\subsection{A monomial basis}
Let $P$ be the polynomial ring over $\Z$ on the 29 formal symbols, with evaluation map $P\to\RZ$.
Let $I_\Delta\subseteq P$ be the \emph{Stanley--Reisner ideal}, generated by the squarefree products in Lemma~\ref{lem:nonfaces}.
None of the generators of $I_\Delta$ involves a frozen indeterminate.
Order the monomials by increasing weight, breaking ties by any monomial order.

\begin{theorem}\label{thm:straight}
The relations \eqref{eq:sort}, \eqref{eq:middle}, \eqref{eq:ridge}, \eqref{eq:face} and \eqref{eq:polar}, used for the minimal nonfaces, form a monic Gr\"obner basis of the kernel of $P\to\RZ$, with initial ideal $I_\Delta$.
The standard monomials form a $\Z$-basis of $\RZ$, and every monomial in $\V$ is a nonnegative integral combination of standard monomials.
\end{theorem}
\begin{proof}
Every nonstandard monomial is divisible by one of the left sides.
By Lemma~\ref{lem:decrease}, reduction terminates.
This gives spanning and the assertion about nonnegative coefficients.

To prove independence over $\Q$ we compare the leading terms of two Hilbert series at $t=1$.
Use the grading by degree in the original cube entries, distinct from the weight used for reduction.
The entries have degree $1$, the face norms and $b_i$ have degree $2$, the $z_B$ have degree $3$ and $h_{ij},d$ have degree $4$.
All the relations are homogeneous.
Let $H(t)$ count standard monomials by this degree, including the frozen factors.
Each facet $C$ contributes the monomials in eight variables from $\F\cup C$.
Intersections of different such sets use at most seven variables.
Consequently
\begin{equation}\label{eq:multiplicity}
 \lim_{t\to1^-}(1-t)^8 H(t)=
 \frac{1}{12}\sum_{C\in\T}\frac{1}{\prod_{x\in C}\deg x}.
\end{equation}
Here $12=1\cdot3\cdot4$ comes from $\F$.
If there are $j$ steps after the mark, the $z$'s contribute $3^j$ to the denominator.
The two face norms together contribute a factor $4$, and the marked steps contribute $1,2$ or $8$.
Summing over the three kinds of marks as in Proposition~\ref{prop:count} gives
\[ \sum_{C\in\T}\frac{1}{\prod_{x\in C}\deg x} =\frac{18}{4}\sum_{j=0}^3 3^{-j} +\frac{24}{8}\sum_{j=0}^2 3^{-j} +\frac{24}{32}\sum_{j=0}^1 3^{-j}=12. \]
Thus the limit in \eqref{eq:multiplicity} is $1$, also the limit for the Hilbert series $(1-t)^{-8}$ of $\RQ$.

If there were a nonzero homogeneous relation among standard monomials, its leading monomial $m$ would use only variables from $\F\cup C$ for some $C$.
Multiplying the relation by every monomial in these eight variables would give relations with distinct standard leading monomials.
Reduce any nonstandard terms in these multiples.
The leading monomials survive, since each reduction strictly decreases weight.
Thus in each degree we have linearly independent elements of the kernel of the map from the vector space on standard monomials to $\RQ$.
The difference $H(t)-(1-t)^{-8}$ would therefore dominate coefficientwise
\[ t^{\deg m}\prod_{v\in\F\cup C}(1-t^{\deg v})^{-1}. \]
The latter has positive limit after multiplication by $(1-t)^8$, a contradiction.
Independence over $\Q$ gives independence over $\Z$.
Since all reductions are monic and the remainder of a relation must be zero, the initial ideal is exactly $I_\Delta$.
\end{proof}

In particular, $\F\cup C$ is algebraically independent for each $C$, and $\RZ$ is free over $\SZ$ on the cluster monomials.
The straightening rules compute all multiplication constants in this basis.

\subsection{Reversing the path}
Reversing a path interchanges the first and third chains. We use this symmetry in the proof of Theorem~\ref{thm:localtorus}.
On the set $\V$ let $\omega$ be the permutation interchanging $a_B$ with $z_{B^c}$ and $p_i$ with $r_i$ for all $B,i$, and fixing $b_i,h_{ij},d$.
Thus $\omega$ reverses the path, complements its vertex indices and keeps the order of the steps within the middle list.
For a square this means that we take the other route across the reversed square.

\begin{prop}\label{prop:symmetry}
Direction permutations and $\omega$ preserve $\Delta$.
The direction permutations act on $\RZ$, and $\omega$ lifts to an involution of $\RZ[1/d]$ given by
\[ a_B\longmapsto z_{B^c}/d,\quad z_B\longmapsto a_{B^c}/d,\quad (p_i,r_i,b_i)\longmapsto (r_i,p_i,b_i)/d,\quad h_{ij}\longmapsto h_{ij}/d^2,\quad d\longmapsto 1/d . \]
\end{prop}
\begin{proof}
By \eqref{eq:choices} we can interchange the first and last lists while interchanging $p_i$ and $r_i$ in every direction.
Permuting the directions preserves all facets and relations.
For the lift, note that $c_M$ goes to $d^{-|M|}c_M$ and $s_M$ to $d^{1-|M|}s_M$ by \eqref{eq:cs}.
After cancelling a common power of $d$, the first two equations in \eqref{eq:sort} are interchanged and the third undergoes $(B,C)\mapsto(C^c,B^c)$.
The equations in \eqref{eq:middle} are interchanged by swapping $U,V$ and replacing $A$ by $(AM)^c$.
The relations \eqref{eq:ridge}, \eqref{eq:face} and \eqref{eq:polar} are likewise preserved up to powers of $d$.
By the presentation of Theorem~\ref{thm:straight} this defines an endomorphism.
It squares to the identity and commutes with all direction permutations.
\end{proof}

\section{Exchange products}\label{sec:exchanges}
For adjacent facets $C$ and $C_x$ write $C^\circ_x=C\setminus\{x\}=C\cap C_x$ and $P_{C,x}=xx^\star$. Our aim is to prove
\begin{equation}\label{eq:field}
 P_{C,x}\in\Frac(\SZ)(C^\circ_x).
\end{equation}
This asserts that the product can be computed without using $x$ or $x^\star$.
We will verify the LP mutation rule separately in Section~\ref{sec:lp}.

\subsection{Boundary flips}\label{sec:boundary}
Let $A,M,Z$ be the three sets of a marked path.
The chart contains $a_A$ and $z_{AM}$, either of which may be frozen.
In a boundary flip we keep one face norm $v$ and replace the other, $x$.

If $M=\mn$, the three faces of $v,x,x^\star$ meet at $A$. By \eqref{eq:polar},
\[ xx^\star=(z_A^2+d a_A^2)/v . \]
If $M=\{i\}$, one norm is in direction $i$ and the other is in one of the two remaining directions.
Exchanging the norm in direction $i$ gives $p_i r_i=b_i^2+d$.
For the other flip, $v$ is $p_i$ or $r_i$.
The product of the two norms being exchanged is constant along the marked edge.
Apply the vertex norm identity at the end of that edge lying in the face of $v$.
We find the missing coordinate there from \eqref{eq:middle}, which gives
\[ z_A=\frac{d a_A+p_i z_{Ai}}{b_i}\quad(v=p_i),\qquad a_{Ai}=\frac{z_{Ai}+r_i a_A}{b_i}\quad(v=r_i). \]
Finally, if the marked steps are $i,j$ in that order, the two face norms are in these directions, and $b_i,h_{ij}$ belong to both clusters.
The exchange products are
\[ p_i r_i=b_i^2+d,\qquad p_j r_j=\frac{(h_{ij}+d)^2+d b_i^2}{b_i^2}. \]
This proves \eqref{eq:field} for all boundary flips.

\subsection{Two graphs for the internal flips}
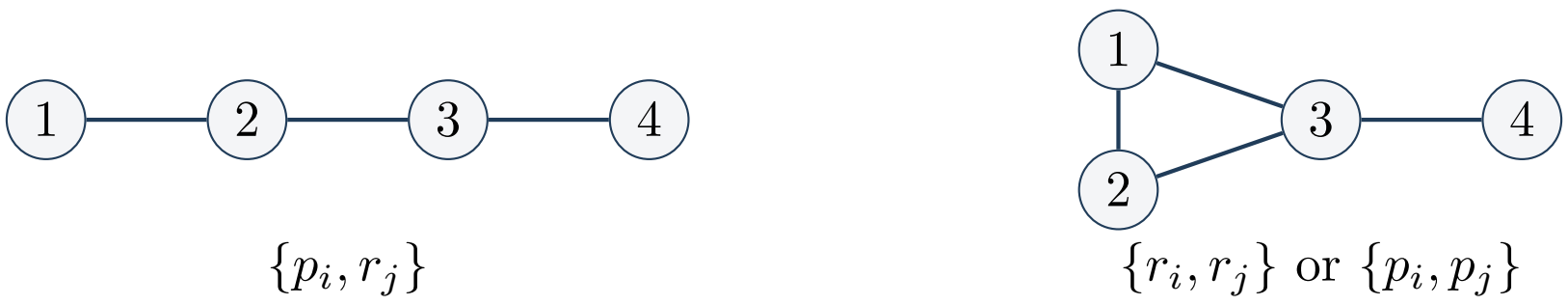
\begin{figure}[htbp]
\centering
\begin{tikzpicture}[dot/.style={circle,draw=navy,inner sep=0pt,minimum size=5.4mm,fill=navy!5,font=\small},
    line/.style={draw=navy,thick}]
 \foreach \x/\n in {0/1,1.38/2,2.76/3,4.14/4} \node[dot] (p\n) at (\x,0) {\n};
 \draw[line] (p1)--(p2)--(p3)--(p4);
 \node[dot] (q1) at (7.36,.48) {1};
 \node[dot] (q2) at (7.36,-.48) {2};
 \node[dot] (q3) at (8.75,0) {3};
 \node[dot] (q4) at (10.13,0) {4};
 \draw[line] (q1)--(q2)--(q3)--(q1) (q3)--(q4);
 \node[font=\small] at (2.07,-1.02) {$\{p_i,r_j\}$};
 \node[font=\small] at (8.75,-1.02) {$\{r_i,r_j\}$ or $\{p_i,p_j\}$};
\end{tikzpicture}
\caption{The graph attached to a pair of face norms. Each internal flip replaces a tube while keeping the other two tubes.}\label{fig:graphs}
\end{figure}

Each cube edge is specified by a pair $\{u,v\}$ of face norms.
The internal flips at this edge take place in the link of $\{u,v\}$ in $\Delta$.
We describe the twelve links using the two graphs in Figure~\ref{fig:graphs}.

A \emph{tube} of a connected graph $G$ is a nonempty proper set of vertices inducing a connected subgraph.
Two tubes are \emph{compatible} if one contains the other or they are disjoint with no edge joining them.
A \emph{tubing} is a collection of pairwise compatible tubes.
All tubings form the \emph{tubing complex}, dual to the graph associahedron \cite{CD}.
This is also the complex obtained by freezing the full-set variable in the graph LP algebra \cite[Corollary~1.5]{LinearLP}.

We use the path $P_4$ on vertices $1,2,3,4$ in this order and the \emph{paw graph}, obtained by adding the edge $13$ to $P_4$.
In graph subscripts, strings of digits denote sets of graph vertices.
The letters $i,j,k$ in Table~\ref{tab:graph} always denote distinct cube directions.

\subsection{Matching polynomials}
For each pair of face norms we assign a value $y_s$ to vertex $s$ and a weight $\lambda_{st}$ to each edge $st$, with $\lambda_{st}=0$ on nonedges.
A \emph{matching} is a set of edges having no common vertices.
For any set $I$ of vertices define its weighted matching polynomial by
\begin{equation}\label{eq:matching}
 Y_I=\sum_{D'\text{ matching in }G[I]}
 (-1)^{|D'|}\prod_{st\in D'}\lambda_{st}
 \prod_{s\in I\setminus V(D')}y_s .
\end{equation}
Here $G[I]$ is the induced subgraph and $V(D')$ is the set covered by $D'$.
Thus $Y_{\mn}=1$, $Y_{\{s\}}=y_s$, and $Y_I$ factors over the connected components.
Classifying matchings according to the edge at $s\in I$ gives the deletion formula
\begin{equation}\label{eq:deletion}
 Y_I=y_sY_{I\setminus\{s\}}-\sum_{t\in I\setminus\{s\}}\lambda_{st}Y_{I\setminus\{s,t\}} .
\end{equation}

\begin{table}[htbp]
\caption{Edge weights, singleton values and connected matching polynomials. The dashes denote disconnected sets in the path.}\label{tab:graph}
\centering\small
\renewcommand{\arraystretch}{1.18}
\setlength{\tabcolsep}{11pt}
\begin{tabular}{@{}cccc@{}}
\toprule
 & $P_4\ \{p_i,r_j\}$ & Paw $\{r_i,r_j\}$ & Paw $\{p_i,p_j\}$\\
\midrule
$\lambda_{12}$&$p_i$&$d$&$d$\\
$\lambda_{13}$&$0$&$\sfZ$&$d\sfA$\\
$\lambda_{23}$&$\sfA\sfZ$&$\sfZ$&$d\sfA$\\
$\lambda_{34}$&$d r_j$&$r_i r_j$&$p_i p_j$\\
\midrule
$Y_1$&$a_{\{j\}}$&$b_i$&$b_i$\\
$Y_2$&$a_{\{k\}}$&$b_j$&$b_j$\\
$Y_3$&$z_{ij}$&$a_N$&$z_{\mn}$\\
$Y_4$&$z_{jk}$&$z_{ij}$&$a_{\{k\}}$\\
\midrule
$Y_{12}$&$\sfA a_{jk}$&$h_{ij}$&$h_{ij}$\\
$Y_{13}$&---&$r_i a_{jk}$&$p_i z_{\{i\}}$\\
$Y_{23}$&$h_{ij}$&$r_j a_{ik}$&$p_j z_{\{j\}}$\\
$Y_{34}$&$\sfZ z_{\{j\}}$&$\sfZ a_{ij}$&$\sfA z_{\{k\}}$\\
$Y_{123}$&$\sfA r_j b_i$&$r_i r_j a_{\{k\}}$&$p_i p_j z_{ij}$\\
$Y_{134}$&---&$r_i\sfZ a_{\{j\}}$&$p_i\sfA z_{ik}$\\
$Y_{234}$&$p_i\sfZ b_j$&$r_j\sfZ a_{\{i\}}$&$p_j\sfA z_{jk}$\\
\midrule
$Y_{1234}$&$\sfA\sfZ p_i r_j$&$\sfA\sfZ r_i r_j$&$\sfA\sfZ p_i p_j$\\
\bottomrule
\end{tabular}
\end{table}

\begin{prop}\label{prop:graphs}
Table~\ref{tab:graph} gives the matching polynomials \eqref{eq:matching} for the stated weights and singleton values.
For a tube $U$ in the column of $\{u,v\}$, write $Y_U=m_U x_U$, where $m_U$ is the monomial in $\F\cup\{u,v\}$ and $x_U$ is the remaining variable.
Then $U\mapsto x_U$ identifies the tubing complex with the link of $\{u,v\}$ in $\Delta$.
\end{prop}
\begin{proof}
For a pair $st$ use $Y_{st}=y_sy_t-\lambda_{st}$.
The path entries follow from \eqref{eq:sort}.
For the paw entries, use $b_i b_j=h_{ij}+d$, \eqref{eq:middle} for $13,23$, and the mixed equation in \eqref{eq:sort} for $34$.

For a larger connected set, \eqref{eq:deletion} gives
\begin{align*}
 Y_{123}&=y_3Y_{12}-\lambda_{13}y_2-\lambda_{23}y_1,&
 Y_{134}&=y_1Y_{34}-\lambda_{13}y_4,\\
 Y_{234}&=y_2Y_{34}-\lambda_{23}y_4,&
 Y_{1234}&=y_4Y_{123}-\lambda_{34}Y_{12}.
\end{align*}
In the path, $Y_{123}$ and $Y_{234}$ reduce to $\sfA(a_{jk}z_{ij}-a_{\{j\}}\sfZ)$ and $\sfZ(a_{\{k\}}z_{\{j\}}-\sfA z_{jk})$, respectively.
Apply \eqref{eq:sort} and then $b_i z_{jk}-d a_{jk}=p_i\sfZ$ for the full set.
In both paw columns the two identities in \eqref{eq:middle} with $M=ij$ give $Y_{123}$, and their singleton versions give $Y_{134},Y_{234}$.
For $Y_{1234}$ use $a_{\{k\}}z_{ij}-h_{ij}=\sfA\sfZ$.

We next verify the assertion about the link.
By \eqref{eq:choices}, in a link a collection is a face precisely when its sets are nested within each family and disjoint across different families, subject to the listed choices of directions.
Indeed, any such collection extends to three ordered lists by filling the gaps in the chains and appending the unused directions.

For the path, a tube on $\{1,2\}$ records an $\Alab$ set under $1\mapsto j,2\mapsto k$.
A tube on $\{3,4\}$ records a $\Zlab$ set under $3\mapsto k,4\mapsto i$.
The two tubes are incompatible exactly when both sets use $k$.
Call a tube meeting both sides a \emph{crossing tube}.
It contains $23$ and records the $\Blab$ set of directions omitted at the two ends, with $1$ representing $j$ and $4$ representing $i$.
Containment of crossing tubes reverses inclusion of the corresponding sets.
A tube on one side is compatible with a crossing tube precisely when contained in it, which means that the two direction sets are disjoint.

For $\{r_i,r_j\}$ the graph vertices $1,2,4$ represent $i,j,k$.
A tube containing $3$ records the $\Alab$ set of the omitted directions.
The tubes on $12$ record $\Blab$ sets and the singleton $4$ records $\Zlab_{\{k\}}$.
For $\{p_i,p_j\}$ interchange $\Alab$ and $\Zlab$.
Since $3$ is joined to each of $1,2,4$, compatibility with a tube containing $3$ is exactly the required disjointness for a tube omitting $3$.
This proves both identifications.
\end{proof}

\subsection{The product on a tube flip}
For vertex sets we write $V-I=V\setminus I$ and $V-b=V\setminus\{b\}$.
We use the weighted form of the Christoffel--Darboux identity for matchings \cite{HL}.
We include its short proof to fix the signs.

\begin{lem}\label{lem:matching}
For distinct $b,c\in V$ we have
\begin{equation}\label{eq:paths}
 Y_{V-b}Y_{V-c}=Y_VY_{V-\{b,c\}}+
 \sum_{P:b\to c}\left(\prod_{st\in E(P)}\lambda_{st}\right)Y_{V\setminus V(P)}^2 ,
\end{equation}
where $P$ runs over simple paths from $b$ to $c$ in $G[V]$, with edge set $E(P)$ and vertex set $V(P)$.
\end{lem}
\begin{proof}
Subtract the first term on the right and call the difference $D_V(b,c)$.
Apply \eqref{eq:deletion} at $b$ in $Y_{V-c}$ and $Y_V$.
The terms containing $y_b$ cancel, leaving
\[ D_V(b,c)=\lambda_{bc}Y_{V-\{b,c\}}^2+\sum_{s\in V\setminus\{b,c\}}\lambda_{bs}D_{V-b}(s,c). \]
Iterating this recursion classifies the paths by their first edge and proves \eqref{eq:paths}.
\end{proof}

Adjoin the full vertex set to a maximal tubing.
Inclusion gives a rooted tree in which the children of a node $W$ are its maximal proper subsets in the tubing.
Exactly one vertex of $W$, its \emph{root vertex}, lies outside all its children.
Deleting this vertex leaves the children as connected components.
For a tube $U$ with parent $V$, let $b,c$ be their respective root vertices.
Then $U$ is the component of $V-c$ containing $b$, and the flip replaces it by the component $U'$ of $V-b$ containing $c$ \cite[Lemmas~3.2 and 3.8]{LinearLP}.

\begin{prop}\label{prop:rational}
Every adjacent pair of facets satisfies \eqref{eq:field}.
\end{prop}
\begin{proof}
Section~\ref{sec:boundary} handles the boundary flips.
For an internal flip, write $I=V-\{b,c\}$.
The components of $I$ are the children of $U$ together with the children of $V$ other than $U$.
These components and all their descendants belong to both tubings.
Factor the left side of \eqref{eq:paths} over components.
Besides $Y_U Y_{U'}$, its factors are the matching polynomials of the components of $I$ that stay separate on adding $b$ or $c$.
Thus we obtain $x_U x_{U'}$ by dividing the right side by these common factors and by $m_Um_{U'}$.

The factor $Y_V$ belongs to a common tube or is the monomial in the last line of Table~\ref{tab:graph}.
Every other polynomial needed on the right is indexed by a subset of $I$, since each path contains $b,c$.
Here $|I|\le2$.
If $I$ has two adjacent vertices $s,t$, the tubing contains $st$ and one singleton, say $t$.
We recover $y_s=(Y_{st}+\lambda_{st})/y_t$.
In all other cases every singleton in $I$ is already common.
Thus the exchange product depends only on the four common variables and the frozen functions.
\end{proof}

\begin{example}
For the three internal flips of $C_0$ in Example~\ref{ex:flips} we take $i=1$, $j=3$ and $k=2$ in the path column.
The tubing is $\{2,23,234\}$.
The flip $23\ex4$ gives $Y_{23}Y_4=Y_{234}+\lambda_{34}Y_2$, the third exchange of \eqref{eq:example}.
The flip $2\ex3$ gives the first.
For $234\ex123$, the unique path from $1$ to $4$ gives
\[ Y_{234}Y_{123}=Y_{1234}Y_{23}+\lambda_{12}\lambda_{23}\lambda_{34}. \]
Cancelling the common monomial gives $b_3b_1=h_{13}+d$.
\end{example}

\begin{example}
Mark $N$ on the path with steps $1,2,3$ and choose the edge in direction $1$.
The cluster is $\{a_{\{1\}},a_{12},a_N,r_2,r_3\}$.
In the paw for $\{r_2,r_3\}$ take $i=2$, $j=3$ and $k=1$.
The tubing $\{3,23,123\}$ admits the flip $123\ex234$.
There are two paths from $1$ to $4$.
The path through $3$ alone omits vertex $2$, and the other path visits all four vertices.
Lemma~\ref{lem:matching} gives
\[ Y_{123}Y_{234}=Y_{1234}Y_{23}+\lambda_{13}\lambda_{34}Y_2^2+\lambda_{12}\lambda_{23}\lambda_{34}. \]
Here $Y_2=b_3=(Y_{23}+\lambda_{23})/Y_3=(r_3a_{12}+\sfZ)/a_N$. Dividing by $r_2 r_3^2\sfZ$ yields
\begin{equation}\label{eq:paw}
 a_{\{1\}}a_{\{2\}}=\sfA a_{12}+\frac{(\sfZ+r_3 a_{12})^2+d a_N^2}{r_3 a_N^2}.
\end{equation}
This exchange has five Laurent monomials, one with coefficient two.
Its straightening relation has only two summands, $\sfA a_{12}$ and $p_3$.
The fraction in \eqref{eq:paw} is the expansion of $p_3$ in the four common variables and the frozen functions.
\end{example}

\section{The Laurent rings}\label{sec:local}
For a facet $C$, we invert its five variables and prove that
\begin{equation}\label{eq:local}
 R_K[C^{-1}]=S_K[C^{\pm1}]\qquad(K=\Z,\Q).
\end{equation}
We first establish primality for use in Section~\ref{sec:lp}.
We then recover the entries by the deletion formula for matchings and remove the frozen denominators by straightening.

\begin{lem}\label{lem:primes}
The 26 mutable variables are pairwise nonassociate primes in both $\RQ$ and $\RZ$.
\end{lem}
\begin{proof}
They are pairwise nonproportional over $\Q$ by Theorem~\ref{thm:straight}.
Over $\Q$ it remains to prove irreducibility.
The entries are indeterminates and the six face norms are signed generic $2\times2$ determinants.
Each $b_i$ is linear in $a_N$ with leading coefficient $-\sfA/2$, and its constant term is not divisible by $\sfA$, by \eqref{eq:slices}.
The leading coefficient of $z_{\mn}$ in $a_N$ is $\sfA^2/2$.
At $\sfA=0$ its constant term is the product of the three singleton entries.
Gauss's lemma applies in both cases.
Interchanging $(\alpha_i,\beta_i)$ with $(\beta_i,-\alpha_i)$ in the directions of $B$ takes $z_{\mn}$ to $z_B$ by \eqref{eq:products} and \eqref{eq:w}.

For $h_{23}$, specialize $a_{\{2\}}=a_{13}=0$.
In the notation of \eqref{eq:slices} this gives $p_1r_1=u_0u_1$ and $q_2q_3=(u_0-u_1)^2-u_3^2$.
Hence
\[ 2h_{23}\big|_{a_{\{2\}}=a_{13}=0}=(u_0-u_1)^2-a_{\{3\}}a_{12}(u_0+u_1). \]
This polynomial is linear in $a_{\{3\}}$ with coprime coefficients.
Indeed $u_0$ and $u_1$ are relatively prime monomials, so $u_0-u_1$ is relatively prime to $u_0+u_1$, and $a_{12}$ does not divide $u_0-u_1$.
A nontrivial factorization of the homogeneous quartic would specialize to one of the same factor degrees, since the specialization is nonzero.
This proves the claim for $h_{23}$ and hence for all $h_{ij}$.

Now let $x$ be mutable and suppose that $x=fg$ in $\RZ$.
Irreducibility over $\Q$ gives, after interchanging the factors if necessary, $f\in\Q^\times$.
Since $\RZ$ is generated by elements of positive degree over $\Z$, we have $\RZ\cap\Q=\Z$.
By Theorem~\ref{thm:straight} the element $x$ is itself part of a $\Z$-basis, so the integer $f$ must be a unit.
Thus $x$ is irreducible and hence prime in $\RZ$ by Proposition~\ref{prop:integral}.
Nonassociation follows by extending scalars to $\Q$.
\end{proof}

\begin{lem}\label{lem:recover}
For every facet $C$ we have $\RZ\subseteq L_C:=\Z[(\F\cup C)^{\pm1}]$.
\end{lem}
\begin{proof}
Use the column of Table~\ref{tab:graph} corresponding to the two face norms in $C$.
Adjoin the full vertex set to the maximal tubing determined by $C$ in Proposition~\ref{prop:graphs}.
For every node $W$ of this tree, $Y_W$ is a monomial in $\F\cup C$ and hence a unit in $L_C$.

We recover the singleton values $y_b$ from the leaves up.
If $b$ is the root vertex of $W$, the components of $W-b$ are the children of $W$.
Thus $Y_{W-b}$ is a product of units, and \eqref{eq:deletion} gives
\[ y_b=\frac{Y_W+\sum_{t\in W-b}\lambda_{bt}Y_{W-\{b,t\}}}{Y_{W-b}}. \]
Each polynomial in the sum involves only singleton values already recovered, and every edge weight belongs to $L_C$.
This proves $y_b\in L_C$ for all four vertices.
We now obtain every $Y_U$ from \eqref{eq:matching}, and every $x_U$ by dividing by the monomial $m_U$.

It remains to recover the eight entries.
For $\ell\notin B$, we use \eqref{eq:z} in the form
\[ p_\ell a_{B\ell}=b_\ell a_B+z_B,\qquad r_\ell a_B=b_\ell a_{B\ell}-z_{B\ell}. \]
For $\{r_i,r_j\}$ the table already gives every entry except $\sfA$, which is frozen.
For $\{p_i,p_j\}$ we have all the half-traces, together with $\sfA$ and $a_{\{k\}}$.
The first formula in directions $i,j$ gives the remaining entries.
For $\{p_i,r_j\}$ start with $\sfA,a_{\{j\}},a_{\{k\}},a_{jk}$.
The first formula in direction $i$ with $B=\{j\},jk$ gives $a_{ij},a_N$.
The second in direction $j$ with $B=\{i\},ik$ then gives $a_{\{i\}},a_{ik}$.
All three columns supply $b_i$ and $b_j$.
Since $b_1-b_i=u_i-u_1$ by \eqref{eq:slices}, Proposition~\ref{prop:integral} completes the proof.
\end{proof}

\begin{cor}\label{cor:positive}
Equation \eqref{eq:local} holds for $K=\Z,\Q$.
Every monomial in $\V$ has a Laurent expansion in $C$ with coefficients in $\NN[\F]$, where $\NN=\{0,1,\ldots\}$.
\end{cor}
\begin{proof}
For a monomial $m$ in $\V$, Lemma~\ref{lem:recover} gives monomials $u$ in $C$ and $v$ in $\F$ such that $vum\in\Z[\F,C]$.
This polynomial is a sum of standard monomials with integer coefficients.
On the other hand, straightening $um$ and multiplying by $v$ gives a standard expansion of $vum$ with nonnegative coefficients, every term divisible by $v$.
The two expansions agree by Theorem~\ref{thm:straight}.
Cancelling $v$ and dividing by $u$ proves the assertion about Laurent expansions.
Since $\V$ generates $\RZ$, we obtain \eqref{eq:local} over $\Z$ and then over $\Q$ by extension of scalars.
\end{proof}

The character formulas following Lemma~\ref{lem:characters} show that every term in the Laurent expansion of a variable has the same character as the variable itself.
Indeed, we can apply the torus action and compare coefficients by linear independence.

\section{LP mutation and the composition torus}\label{sec:lp}
The preceding sections provide the coordinate rings and the exchange products.
We now show that they determine the entire LP mutation rule.
After proving Theorem~\ref{thm:main}, we use the exchange polynomials to detect the composition torus.

\subsection{Seeds and mutation}
We recall the definitions of \cite[Sections~2--3]{LP}.
Let $S$ be a unique factorization domain containing $\Z$, and fix a rational function field $L$ over $\Frac(S)$.
A seed consists of a finite algebraically independent set $C$ over $\Frac(S)$ with $L=\Frac(S)(C)$, together with one irreducible \emph{exchange polynomial} $F_x\in S[C\setminus\{x\}]$ for each $x\in C$.
No cluster variable may divide $F_x$.

The exchange Laurent polynomial $\fh_x$ is $F_x$ times a Laurent monomial in $C\setminus\{x\}$ with coefficient one and nonpositive exponents.
For each $w\ne x$ in $C$, substituting $w=F_w/u$ with $u$ an indeterminate must give an element of $S[(C\setminus\{w\})^{\pm1},u^{\pm1}]$ that is not divisible by $F_w$. This determines the exponents uniquely \cite[Lemma~2.3]{LP}.

\emph{Mutation} at $x$ replaces $x$ by $x'=\fh_x/x$ and assigns $F_x$ to $x'$.
For $w\ne x$, the polynomial $F_w$ stays unchanged up to a unit if it is independent of $x$.
Otherwise $E=\fh_x|_{w=0}$ is defined and nonzero \cite[Lemma~2.7]{LP}.
In $F_w$ substitute $x=E/x'$.
For each irreducible factor of $E$ in $S[(C\setminus\{x,w\})^{\pm1}]$, divide out the highest power dividing the substituted expression.
Multiply by a Laurent monomial with coefficient in $S^\times$ to obtain a polynomial with no mutable variable factor.
This determines the new exchange at $w$ up to a unit of $S$.
Mutation preserves the seed axioms and is involutive up to units \cite[Propositions~2.15 and~2.16]{LP}.

An \emph{LP pattern} is a connected collection of seeds closed under a chosen mutation in each direction at each seed.
The associated LP algebra is the $S$-algebra generated by its cluster variables.
Seeds are \emph{equivalent} if, after matching their variables, corresponding variables and exchange polynomials in the ambient field differ by units of $S$.
A pattern is normalized if equivalent seeds in it coincide.

Write $\mathcal L(C)=S[C^{\pm1}]$ for the Laurent ring of a cluster $C$.

\subsection{Recovering the exchange polynomials}
For a nonzero Laurent polynomial $P$ in the variables of $C$, let $\nu_y(P)$ be the smallest exponent of $y$ that occurs.
Define its \emph{polynomial part} by
\[ \pol_C(P)=P\prod_{y\in C}y^{-\nu_y(P)}. \]
This removes only monomial factors in the mutable variables. All coefficient factors are kept.

\begin{prop}\label{prop:recognize}
Let $R$ be a domain containing $S$, and let a connected graph have as vertices distinct $n$-element subsets $C$ of $R$.
Suppose that each $C$ has exactly one neighbor $C_x=(C\setminus\{x\})\cup\{x^\star\}$ in each direction $x\in C$, and these are all the edges.
Assume the following conditions.
\begin{enumerate}
\item The distinct elements in the union of the sets $C$ are pairwise nonassociate primes in $R$.
\item Every $C$ is algebraically independent over $\Frac(S)$, and $R[C^{-1}]=S[C^{\pm1}]$.
\item For each edge, $P_{C,x}=xx^\star$ lies in $\Frac(S)(C\setminus\{x\})$.
\end{enumerate}
The seeds with exchange polynomials $F_{C,x}=\pol_C(P_{C,x})$ form a normalized LP pattern with the given exchange graph.
The exchange Laurent polynomials are $P_{C,x}$, and the associated upper algebra is $R$.
\end{prop}
\begin{proof}
Write $C^\circ_x=C\setminus\{x\}$.
Since $P_{C,x}\in R\subseteq S[C^{\pm1}]$, condition (iii) and independence imply that only exponent zero in $x$ occurs.
Thus $P_{C,x}\in S[(C^\circ_x)^{\pm1}]$, and the polynomial part is the same from either end of the edge.

\para{Irreducibility}
The element $v_x=F_{C,x}/x$ is $x^\star$ times a Laurent monomial in the common variables.
Hence $v_x$ is transcendental over $\Frac(S)(C^\circ_x)$ and
\begin{equation}\label{eq:neighbor}
 S[(C^\circ_x)^{\pm1},v_x^{\pm1}]=\mathcal L(C_x)=R[C_x^{-1}].
\end{equation}
The prime $x$ stays prime here by (i), and $F_{C,x}=xv_x$ is associated to it.
In a factorization of $F_{C,x}$ in $S[C^\circ_x]$, some factor must become a Laurent unit.
Such a factor is a unit of $S$ times a monomial in the common variables.
By definition of the polynomial part no variable divides $F_{C,x}$, proving irreducibility.
We now have seeds $\Sigma_C$.

\para{The Laurent normalization}
Fix $w\in C^\circ_x$.
We can test the defining substitution $w=F_{C,w}/u$ by taking $u=v_w$, in view of \eqref{eq:neighbor} in direction $w$.
The result for $P_{C,x}$ is Laurent since $P_{C,x}\in R$.
In $\mathcal L(C_w)$, the polynomial $F_{C,w}$ is associated to $w$.
The prime $w$ divides neither $x$ nor $x^\star$ in $R$ and it divides none of the elements inverted in $R[C_w^{-1}]$.
Hence $F_{C,w}$ does not divide the substituted product.
The exponent of $w$ in $P_{C,x}/F_{C,x}$ cannot be positive, since a positive exponent would supply a factor $F_{C,w}$ upon substitution.
These tests for all $w$ give $\fh_{C,x}=P_{C,x}$, so mutation at $x$ has cluster $C_x$.

\para{Compatibility under mutation}
Starting at each seed $\Sigma_C$ separately, allow all sequences of LP mutations.
By Fei's LP starfish theorem \cite[Theorem~1.3]{FeiLP}, the full upper algebra of this seed is
\[ \mathcal L(C)\cap\bigcap_{x\in C}\mathcal L(C_x)=R. \]
Indeed, all these Laurent rings contain $R$ by (ii).
If $f/\prod_{x\in C}x^{m_x}$ belongs to the intersection, with $f\in R$ and $m_x\ge0$, then membership in $R[C_x^{-1}]$ implies $x^{m_x}\mid f$ in $R$ by (i).
The primes are pairwise nonassociate, so the product of their indicated powers divides $f$.

Now $\mu_x(\Sigma_C)$ and $\Sigma_{C_x}$ have the same coordinates and the same full upper algebra, since mutation preserves the latter.
By exchange uniqueness \cite[Proposition~1.3]{FeiTheta} their ordinary exchange polynomials agree up to units of $S$.
We may therefore choose the units so that $\mu_x(\Sigma_C)=\Sigma_{C_x}$.
Distinct vertices give inequivalent seeds by (i), proving normalization.
\end{proof}

\begin{proof}[Proof of Theorem~\ref{thm:main}]
Apply Proposition~\ref{prop:recognize} with $S=S_K$ and $R=R_K$.
The graph hypotheses follow from Proposition~\ref{prop:sphere}, primality from Lemma~\ref{lem:primes}, and the two coordinate conditions from Theorem~\ref{thm:straight}, \eqref{eq:local} and Proposition~\ref{prop:rational}.
The variables together with $\F$ generate $R_K$ by definition, so the LP algebra equals its upper algebra.
The count and the integral model follow from Propositions~\ref{prop:count} and~\ref{prop:integral}.
Lemma~\ref{lem:nonfaces} and Theorem~\ref{thm:straight} give the asserted Gr\"obner basis and the basis of cluster monomials.
\end{proof}

\begin{remark}
No seed is linear. By Section~\ref{sec:boundary}, a boundary flip has polynomial part $z_A^2+d a_A^2$ at a vertex mark $A$ and $b_i^2+d$ at a step or square starting in direction $i$.
Every seed also has an exchange with denominator a face norm or $b_i^2$.
\end{remark}

\begin{cor}\label{cor:atomic}
The cluster monomial basis of $\RZ$ is \emph{atomic}.
An element has coefficients in $\NN[\F]$ in every cluster Laurent expansion if and only if its coefficients in this basis belong to $\NN[\F]$.
\end{cor}
\begin{proof}
Suppose a standard monomial $m$ occurs in the Laurent expansion of a standard monomial $n$ in the eight coordinates of a chart supporting $m$.
Set all eight coordinates of a chart supporting $n$ equal to one.
All variables then take positive integral values by Corollary~\ref{cor:positive}.
Thus the term involving $m$ contributes at least one and every other term is positive.
Since $n$ evaluates to one, the expansion is just $m$.
Thus $n=m$, and by linearity the Laurent coefficient of $m$ is its basis coefficient.
Corollary~\ref{cor:positive} gives the converse.
\end{proof}

Over $\Q$ fix a translation-invariant total order on the exponent lattice $\Z^{\F\cup C}$ of a chart.
Divide each standard monomial by the coefficient of its least term in this chart.
Since each is a monomial in a reachable chart, the resulting elements belong to every basis constructed in \cite[Theorem~2.1 and Corollary~2.2]{FeiTheta}.
They exhaust that basis by Theorem~\ref{thm:straight}.

\subsection{Homogeneity and the composition torus}\label{sec:localtorus}
Fix an LP pattern over $S$ as in Section~\ref{sec:lp} and a ring homomorphism $S\to\mathbb R$.
Suppose that in the Laurent expansion of each cluster variable in each cluster, every nonzero coefficient in $S$ has strictly positive image.
In particular, specialization preserves the support.
A \emph{positive point} is an evaluation extending this homomorphism and taking positive values on all cluster variables.
Arbitrary positive values in any one cluster specify such a point uniquely, by Laurent expansion.
We give every coefficient weight zero.
A Laurent polynomial is \emph{homogeneous} for a real weight vector if its monomials all have the same weight, the scalar product of that vector with the exponent vector.

Fix a cluster $C$ and a positive point $E$.
For each cluster variable $f$ let $\mathcal A(f)\subset\Z^C$ be the support of its Laurent expansion in $C$.
For a set $B$ of cluster variables, define
\[ W(B)=\operatorname{span}_{\mathbb R}\{\alpha-\beta:f\in B,\ \alpha,\beta\in\mathcal A(f)\}. \]
Write $x^\star$ for the replacement of $x\in C$ under mutation and $P_x=xx^\star$.
Let $W=W(\{x^\star:x\in C\})$.
The supports of $x^\star$, $P_x$ and $F_x$ differ only by translations, so they give the same differences of exponents.
For a positive point $X$ write $w(X)=\bigl(\log(y(X)/y(E))\bigr)_{y\in C}$.

For Laurent coefficient rings over an algebraically closed field of characteristic zero, Fei \cite[Corollary~1.4]{FeiTheta} describes the diagonal translations preserving the upper LP algebra in its marked Laurent field by the lattice of exchange exponent differences.
Here we fix the coefficients and use equality in the arithmetic--geometric mean inequality to detect the corresponding weights at positive points.

\begin{prop}[Homogeneity criterion]\label{prop:homogeneity}
A weight $w\in\mathbb R^C$ makes every cluster variable homogeneous in $C$ if and only if $w\in W^\perp$.
For any set $B$ of cluster variables the following tests hold.
\begin{enumerate}
\item Suppose $X_1,\ldots,X_r$ are positive points, $r\ge2$, with $\prod_\nu y(X_\nu)=y(E)^r$ for all $y\in C$.
Then $\prod_\nu f(X_\nu)=f(E)^r$ for all $f\in B$ if and only if $w(X_\nu)\in W(B)^\perp$ for every $\nu$.
\item Let $X$ be positive and let $Y$ have coordinates $y(Y)=y(X)^2/y(E)$ in $C$.
Then $f(E)f(Y)=f(X)^2$ for all $f\in B$ if and only if $w(X)\in W(B)^\perp$.
\end{enumerate}
For either test, the equalities on $B$ imply the equalities on every cluster variable for all positive inputs if and only if $W(B)=W$.
\end{prop}
\begin{proof}
Necessity follows by taking the first mutation partners $x^\star$.
Conversely, for $w\in W^\perp$ each $P_x$ and each $F_x$ is homogeneous.
Give $x^\star$ weight $\deg_w P_x-w_x$.
In the mutation rule of \cite[\S 2.2]{LP}, the substitution $x\mapsto (P_x|_{y=0})/x^\star$, whenever required, preserves weight.
Removing common factors also preserves homogeneity.
Indeed, the difference between the highest and lowest weights of a nonzero Laurent polynomial is nonnegative and additive under multiplication, so every factor of a homogeneous product is homogeneous.
This proves the assertion by induction along a mutation path, since the resulting homogeneous quotients are Laurent polynomials.
In particular $W(B)\subseteq W$ for every $B$.
For the corresponding grading argument in cluster algebras see \cite[Lemma~2.3]{GSV}.

For (i), write $w^{(\nu)}=w(X_\nu)$, so that $\sum_\nu w^{(\nu)}=0$.
Fix $f\in B$ and write $\pi_\alpha$ for the value of its term of exponent $\alpha$ at $E$, divided by $f(E)$.
These numbers are positive and sum to one.
The weighted arithmetic--geometric mean inequality gives
\[ \frac{f(X_\nu)}{f(E)} =\sum_{\alpha\in\mathcal A(f)}\pi_\alpha e^{\alpha\cdot w^{(\nu)}}\ \ge\ \exp\left(\sum_{\alpha\in\mathcal A(f)}\pi_\alpha\,\alpha\cdot w^{(\nu)}\right). \]
The lower bounds multiply to one.
Equality in the product holds exactly when equality holds for each $\nu$, that is, when $\alpha\cdot w^{(\nu)}$ is constant on $\mathcal A(f)$ for each $\nu$.
Taking all $f\in B$ gives (i).
For (ii) apply (i) with base $X$ and inputs $E,Y$.
Their logarithmic ratios to $X$ are $-w(X)$ and $w(X)$.

The span for the set of all cluster variables equals $W$ by the homogeneity assertion.
If $W(B)\subsetneq W$, take $w\in W(B)^\perp\setminus W^\perp$.
For (i) choose points with logarithmic ratios $w,-w,0,\ldots,0$, and for (ii) choose $X$ with $w(X)=w$.
These points satisfy the equalities on $B$ but fail at least one equality on a cluster variable.
\end{proof}

\begin{proof}[Proof of Theorem~\ref{thm:localtorus}]
By Corollary~\ref{cor:positive}, the hypotheses of Proposition~\ref{prop:homogeneity} hold at every positive specialization of $\F$.
For $E$ a positive real cube, let $U$ be the set of $w(X)$ for $X\in T(E)$.
The character formulas following Lemma~\ref{lem:characters} make $U$ a plane in $\mathbb R^C$.
Indeed the two face norms in distinct directions give independent coordinates on it.

The square $Y=S_C^E(X)$ agrees with the square computed after mutation at $x$ precisely when $x^\star(E)x^\star(Y)=x^\star(X)^2$, since the other four variables are common to both clusters.
Agreement in all clusters is equivalent to the square equalities for all variables.
By Proposition~\ref{prop:rigidity} this holds precisely on $T(E)$.
Proposition~\ref{prop:homogeneity} therefore gives $W^\perp=U$ and $\dim W=3$.
For the product test \eqref{eq:localproduct}, the same proposition shows that agreement in the neighboring clusters places each $X_\nu$ on $T(E)$ and gives the product equalities for every variable.

For $I\subseteq C$ let $W_I=W(\{x^\star:x\in I\})$.
The neighbors in directions $I$ suffice for either test exactly when $\dim W_I=3$.
If the dimension is smaller and $E$ is rational, the counterexamples in the proposition can even be chosen rational.
Both spaces of weights are defined over $\Q$, so take $w$ to be $\log 2$ times an integral vector and use \eqref{eq:local}.

Subtracting the unique vector of $U$ with the same two face weights leaves both face weights zero and changes none of the homogeneity conditions.
We compute ranks in the remaining three weights, those of the variables read from the path.
Call $\dim W_{\{x\}}$ the \emph{rank of the exchange} at $x$.
An internal exchange has rank at most two since $P_x$ omits $x$ itself.

\smallskip
\noindent\emph{Boundary exchanges.}
We use the formulas in Section~\ref{sec:boundary}.
At a marked vertex $A$ both boundary exchanges have rank one, from the two terms of $z_A^2+d a_A^2$.
For a step or square starting in direction $i$, the exchange $p_i r_i=b_i^2+d$ has rank one.
At a square with second step $j$ the other exchange has rank two, since the terms of $((h_{ij}+d)^2+d b_i^2)/b_i^2$ have equal weight precisely when $w_{h_{ij}}=w_{b_i}=0$.

At a single marked step from $A$ to $Ai$, the other exchange uses one of the expressions
\[ \left(\frac{d a_A+p_i z_{Ai}}{b_i}\right)^2+d a_A^2,\qquad   z_{Ai}^2+d\left(\frac{z_{Ai}+r_i a_A}{b_i}\right)^2 , \]
divided by a face norm of weight zero.
In both cases the square forces $w_{a_A}=w_{z_{Ai}}$, and comparison with the remaining term forces $w_{b_i}=0$.
These are independent since at most one of $a_A,z_{Ai}$ is frozen.
Thus every exchange has rank at most two.
Whenever an exchange has rank two, some second exchange increases the rank to three, because $\dim W_C=3$.
Otherwise each exchange contributes at most one independent condition, and exactly three exchanges suffice since their spans generate $W$.

\noindent\emph{Internal exchanges at a marked vertex.}
Direction permutations and reversal preserve the ranks by Proposition~\ref{prop:symmetry}, since powers of the frozen variable $d$ have weight zero.
We may assume the steps are $1,2,3$ and the mark is $\mn$ or $\{1\}$.
In both cases interchanging the last two steps gives the exchange
\[ z_{12}z_{13}=z_{\{1\}}z_N+d r_1 \]
by \eqref{eq:sort}.
If $r_1$ is absent, we expand it in the chart to compute the rank of this exchange.

First take the mark $\mn$.
The path gives $z_{\mn},z_{\{1\}},z_{12}$.
Write $u,v$ for the weights of the first two.
If $p_1$ occurs, then \eqref{eq:middle} and $p_1r_1=b_1^2+d$ give
\[ r_1=\frac{(d a_{\mn}+p_1 z_{\{1\}})^2+d z_{\mn}^2}{p_1 z_{\mn}^2}. \]
The terms of $r_1$ include weights $-2u,2v-2u,0$.
If $p_1$ is absent, both $p_2,p_3$ occur, and \eqref{eq:polar} and \eqref{eq:sort} give
\[ r_1=\frac{z_{\{1\}}^2+d a_{\{1\}}^2}{p_2p_3},\qquad   a_{\{1\}}=\frac{a_{\mn}z_{\{1\}}+p_2p_3}{z_{\mn}}. \]
Now the weights include $2v,2v-2u,-2u$.
In either case positivity precludes cancellation and equality of weights forces $u=v=0$.
This exchange has rank two.

Next take the mark $\{1\}$.
Write $u,v,w$ for the weights of $a_{\{1\}},z_{\{1\}},z_{12}$, respectively.
If the two faces are $p_2,p_3$, the same formula for $r_1$ gives the weights $2v,2u$ and the term $z_{\{1\}}z_N$ has weight $v$.
Again the rank is two.

The remaining pairs are $r_1,p_j$ for $j=2,3$.
The exchange at $z_{12}$ now gives just $v=0$, and both face exchanges give $u=v$.
For the flip of $a_{\{1\}}$ we mark the first step.
For the flip of $z_{\{1\}}$ we mark the second step if $j=2$ and move the vertex mark to $12$ if $j=3$.
Equations \eqref{eq:middle} and \eqref{eq:sort} give
\[
 a_{\{1\}} b_1=z_{\{1\}}+r_1 a_{\mn},\qquad
 \begin{cases}
 z_{\{1\}} b_2=d a_{\{1\}}+p_2 z_{12} & (j=2),\\
 z_{\{1\}} a_{12}=a_{\{1\}}z_{12}+r_1p_3 & (j=3).
 \end{cases}
\]
The first gives $v=0$ and the second gives $u=w$ or $u+w=0$, respectively.
Thus every exchange has rank one.
On each of the six paths, precisely two choices of the auxiliary edge at each of the two interior vertices give one $p$ and one $r$.
This gives $6\cdot2\cdot2=24$ clusters requiring three neighbors and $192-24=168$ requiring two.
\end{proof}

\para{Testing the three Gauss families}
In the cluster $C_0$ of \eqref{eq:example} we may compare two immediate neighbors, or we may follow two mutations and use only the last variable obtained.
In the second case we need only the five coordinates of $C_0$ and one additional variable.

\begin{cor}\label{cor:six}
Fix $E_*$ and $k$ as in Theorem~\ref{thm:reconstruction}.
Suppose $Y_i(A)$ are positive integral cubes with $Y_i(1)=E_*$ and with $\F_{\mn},\F_{\{i\}}$ fixed at their values on $E_*$ in family $i$.
Define
\[ n_A=\frac{p_1(Y_3(A))}{\gcd_{B\in G}p_1(Y_3(B))}. \]
These families satisfy all the requirements of Theorem~\ref{thm:reconstruction} if and only if the following two conditions hold.
\begin{enumerate}
\item For every $A\in G$ we have
\[ y(Y_1(A))y(Y_2(A))y(Y_3(A))=y(E_*)^3 \qquad (y\in\{a_{121},b_3,h_{13},p_1,r_3,a_{221}\}). \]
\item The integers $n_A$ satisfy $n_A^k\mid g(E_*)$ for every $A\in G$, and their classes satisfy $\chi_*(n_A)=A\chi_*(n_1)$.
\end{enumerate}
In (i) we may replace $a_{221}$ by the pair $r_1,z_{122}$.
\end{cor}
\begin{proof}
Write $u=a_{121}$, $b=b_3$ and $h=h_{13}$.
Mutate first at $p_1$ and then at $h$, obtaining $r_1$ and $a_{12}=a_{221}$, respectively.
Indeed, the resulting cluster $\{u,a_{12},b,r_1,r_3\}$ comes from the path $2,1,3$ with the last step marked.
By \eqref{eq:middle} with $A=\{2\}$, $U=\{1\}$ and $V=\{3\}$, and by \eqref{eq:example},
\[ h a_{12}=\sfZ p_3+u b r_1 =\frac{\sfZ(b^2+d)}{r_3}+\frac{u\big((h+d)^2+d b^2\big)}{p_1 b}. \]
The right side is homogeneous precisely when
\[ w_b=w_h=0,\qquad w_u=w_{p_1}-w_{r_3}. \]
Indeed, the first summand forces $w_b=0$, the square in the second forces $w_h=0$, and the two summands must have equal weight.
These three independent equations show that $\dim W(\{a_{12}\})=3$ in $C_0$.
The two immediate neighbors obtained by mutating $p_1$ or $h$ give the same conditions.
In \eqref{eq:example} the exchange at $p_1$ forces $w_h=w_b=0$, after which the exchange at $h$ forces $w_{p_1}=w_{r_3}+w_u$.

By Proposition~\ref{prop:homogeneity} and Theorem~\ref{thm:localtorus}, either version of (i) places the three inputs on $T(E_*)$ and gives their exact diagonal identity.
Conversely, that identity implies both versions of (i).
By \eqref{eq:boundaryratios} and \eqref{eq:threeproduct}, the three families now have the common parameter $\tau_A=p_1(Y_3(A))/p_1(E_*)=n_A/n_1$.
Since $\gcd_{A\in G} n_A=1$, these are exactly the integers obtained by clearing the denominators of all $\tau_A$ with the least common denominator.
By \eqref{eq:translated} and the proof of Theorem~\ref{thm:reconstruction}, condition (ii) is now necessary and sufficient for the prescribed classes and products, including projectivity at every step.
\end{proof}

We return to Example~\ref{ex:hexagon}.
On $T(E_*)$ write $\lambda_i=p_i(X)/p_i(E_*)$ for the face ratios of $X$.
For $(y_1,\ldots,y_6)=(a_{121},b_3,h_{13},p_1,r_3,a_{221})$, the six characters are
\[ \left(\frac{y_j(X)}{y_j(E_*)}\right)_{j=1}^6=(\lambda_2^{-1},1,1,\lambda_1,\lambda_3^{-1},\lambda_3). \]
Indeed, $a_{221}=a_{12}$ scales by $(\lambda_1\lambda_2)^{-1}=\lambda_3$.
For the nonprincipal class $A$ and $\tau_A=3$, the face ratios of $Y_1(A),Y_2(A),Y_3(A)$ are the cyclic permutations of $(1,3,1/3)$.
Their componentwise product is $(1,1,1)$, so the six equalities in (i) hold.
Since $p_1(E_*)=9$ and $p_1(Y_3(A))=27$, we get $n_1=1$ and $n_A=3$.
Since $\chi_*(3)=A$ and $g(E_*)=3^2$, condition (ii) holds for $k=2$.
Corollary~\ref{cor:six} therefore verifies the composition law for all the mixed products in Figure~\ref{fig:hexagon}.

\section*{Declaration of generative AI and AI-assisted technologies}
The authors used ChatGPT 6.0 pro to explore proof arguments and revise the exposition. The authors take full
responsibility for the mathematical content.

\end{document}